\documentclass[a4paper,oneside,reqno]{amsart}

\usepackage{amsmath}
\usepackage{amssymb}
\usepackage{amsthm}
\usepackage{xsavebox}
\usepackage{tikz}
\usepackage{tikz-cd}
\usepackage{tubes}
\usepackage{physics}
\usepackage{stmaryrd}
\usepackage[a4paper, total={6in, 8in}]{geometry}
\usepackage{mathtools}
\usepackage{cmll}

\usepackage[colorlinks=true]{hyperref}
\hypersetup{allcolors=[rgb]{0.1,0.1,0.4}}

\usetikzlibrary{backgrounds}
\pgfdeclarelayer{edgelayer}
\pgfdeclarelayer{nodelayer}
\pgfsetlayers{background,edgelayer,nodelayer,main}
\tikzset{l/.style={font=\fontsize{8}{8}\selectfont}}

\newcommand{\morph}[1]{\xrightarrow{#1}}

\newcommand{\pmorph}{\relbar\joinrel\mapstochar\joinrel\rightarrow}
\newcommand{\cat}[1]{\mathcal{#1}}

\newcommand{\opcat}[1]{#1^\mathrm{op}}
\newcommand{\set}{\mathsf{Set}}
\newcommand{\cosmos}{\mathcal{V}}

\newcommand{\Cat}{\mathsf{Cat}}
\newcommand{\Prof}{\mathsf{Prof}}
\newcommand{\StProf}{\mathsf{StProf}}

\newcommand{\VProf}{\cosmos\text{-}\mathsf{Prof}}

\newcommand{\End}{\mathsf{End}}

\newcommand{\colim}{\mathrm{colim}}
\newcommand{\psh}[1]{[#1^\text{op},\cosmos]}
\newcommand{\copsh}[1]{[#1,\cosmos]}

\newcommand{\bl}{\mathord{=}}

\newcommand{\projtimes}{\mathrel{\widehat{\otimes}_\pi}}
\newcommand{\injtimes}{\mathrel{\widehat{\otimes}_\varepsilon}}
\newcommand{\poptimes}{\mathrel{\widehat{\otimes}}_\mathrm{pop}}
\newcommand{\htimes}{\mathrel{\widehat{\otimes}_h}}
\newcommand{\barotimes}{\mathrel{\overline{\otimes}}}
\newcommand{\barseq}{\mathrel{\overline{\seq}}}
\newcommand{\Chu}{\mathsf{Chu}}

\newcommand{\StEnv}{\mathsf{StEnv}}

\newcommand{\seq}{\varolessthan}

\newcommand{\nats}{\mathbb{N}}
\newcommand{\complex}{\mathbb{C}}
\newcommand{\pcomplex}[1]{\prescript{(#1)}{}\complex}
\newcommand{\reals}{\mathbb{R}}

\newcommand{\B}{\cat{B}}
\newcommand{\C}{\cat{C}}
\newcommand{\D}{\cat{D}}
\newcommand{\E}{\mathcal{E}}
\newcommand{\M}{\mathcal{M}}

\newcommand{\mat}{\mathsf{Mat}}

\newcommand{\fvect}{\mathsf{FVect}}

\newcommand{\vect}{\mathsf{Vect}}

\newcommand{\fhilb}{\mathsf{FHilb}}

\newcommand{\hilb}{\mathsf{Hilb}}

\newcommand{\ban}{\mathsf{Ban}}
\newcommand{\os}{\mathsf{OS}}
\newcommand{\fos}{\mathsf{FOS}}
\newcommand{\mns}{\mathsf{MNS}}

\newcommand{\BanProf}{\Prof_\ban}
\newcommand{\BanStProf}{\StProf_\ban}

\newtheorem{thm}{Theorem}

\newtheorem{prop}{Proposition}
\newtheorem{cor}{Corollary}

\theoremstyle{definition}
\newtheorem{defn}{Definition}
\theoremstyle{remark}
\newtheorem{example}{Example}
\newtheorem*{remark}{Remark}

\usetikzlibrary{backgrounds}
\pgfdeclarelayer{edgelayer}
\pgfdeclarelayer{nodelayer}
\pgfsetlayers{background,strings,edgelayer,nodelayer,foreground,main}
\tikzstyle{every picture}=[baseline={([yshift=-.6ex]current bounding box.center)}]

\usepackage[backend=biber,backref=true,maxnames=10,style=trad-plain]{biblatex}
\usepackage[colorlinks=true]{hyperref}
\hypersetup{allcolors=[rgb]{0.1,0.1,0.4}}

\author{James Hefford}

\title[Operator Spaces as a Localisation]{Operator Spaces as a Localisation}

\begin{document}

\begin{abstract}
  We show that matricially normed spaces are equivalent to a certain category of Banach space enriched endoprofunctors.
  We recover the projective and Haagerup tensor products as Day convolution and the coend, respectively, and their duoidal interchange as an instance of the canonical duoidal structure on the endomorphism category of an right-adjoint pseudomonoid.
  We show that operator spaces are a localisation of the category of strong matricially normed spaces and use this to give another proof of the local countable presentability of this category, extending this to the Banach space enriched setting.
  We then give a general construction of a BV-category by localising a normal duoidal category with certain properties and show that this recovers the injective tensor in the case of operator spaces.
\end{abstract}

\maketitle

\section{Introduction}

Operator spaces have attracted some attention recently within the categorical community due to the rich algebraic structures they support: namely, the existence of many tensor products and additive structures which interact intricately.
The category $\os$ of operator spaces permits at least three interesting tensor products: the projective tensor $\projtimes$, the Haagerup tensor $\htimes$ and the injective tensor $\injtimes$.
It has been shown that the subcategory $\fos$ of finite dimensional operator spaces forms a BV-category in the sense of \cite{blute_BV}, which means, roughly, that $(\projtimes,\htimes)$ and $(\htimes,\injtimes)$ are normal duoidal categories, $(\projtimes,\injtimes)$ is isomix $\ast$-autonomous and the Haagerup tensor is self-dual $(X\htimes Y)^* \cong X^*\htimes Y^*$ \cite{li_operator_spaces}.
BV-categories were intended as minimal models of their namesake logic BV \cite{guglielmi} which is a non-commutative extension of multiplicative linear logic and thus a BV-category is $\ast$-autonomous $(\otimes,\parr)$ with an additional non-symmetric, self-dual tensor $\seq$.
While it remains to be proven that BV-categories are actually models of the logic BV, it has recently been shown that \textit{strong} BV-categories (of which $\fos$ is an example) are sound for BV \cite{acclavio}.
Therefore, $\fos$ is a model of multiplicative linear logic and a candidate model of BV.

The category $\os$ has also been shown to be locally countably presentable \cite{lindenhovius} so that it permits the construction of cofree coalgebras by the special adjoint functor theorem.
This makes $\os$ a model of intuitionistic linear logic and by applying the Chu construction \cite{chu} it was shown that it becomes a full model of linear logic.
The resulting model has some interesting connections to quantum theory: the objects $(X,Y,p)$ were given an interpretation where the positive polarity object $X$ is the Schrödinger picture, the negative polarity object $Y$ is the Heisenberg picture and $p:X\otimes Y\morph{}I$ is the canonical pairing between the two.

Around the same time, in work involving the author, and with the intention of modelling higher-order quantum theory, it was shown that the Chu construction is the cofree BV-category on a $\otimes$-closed $\otimes$-symmetric normal duoidal category (with sufficient pullbacks) \cite{hefford_bv} generalising the known result for closed symmetric monoidal categories \cite{pavlovic_chu}.
For any symmetric monoidal $\cosmos$-category $\C$ there is a universal construction of a normal duoidal $\cosmos$-category: one passes to the $\cosmos$-category $\Prof(\C) = [\opcat{\C}\otimes\C,\cosmos]$ of endoprofunctors which is duoidal as the endomorphism $\cosmos$-category of a right-adjoint pseudomonoid (a map monoidale) \cite{day_algebroids,garner}.
One can then normalise this $\cosmos$-category to yield strong endoprofunctors $\StProf(\C)$ \cite{pastro_street} which inherits the duoidal structure with the two units forced to coincide \cite{garner,earnshaw}.
Thus, by applying the Chu construction we arrive at the \textit{strong Hyland envelope} $\StEnv(\C):=\Chu(\StProf(\C),1)$ which is a BV-category, giving a general construction of a BV-category from any symmetric monoidal category.

In terms of applications, this general construction is of much interest for it gives a model of higher-order quantum theory upon taking $\C$ to be the category $\mathsf{CPTP}$ of completely positive trace preserving maps \cite{wilson_supermaps,hefford_supermaps,hefford_bv} and thus is a good model of higher-order theories over any symmetric monoidal base.
The morphisms can be shown to be equivalent to quantum supermaps \cite{chiribella_supermaps} also known as process matrices \cite{oreshkov}, encompassing both those supermaps that possess a faithful causal decomposition, known as \textit{quantum combs} \cite{chiribella_circuits,chiribella_networks}, and more general black-box supermaps such as the quantum switch which cannot be expressed as deterministic quantum circuits with holes \cite{chiribella_switch}.
These latter objects can be interpreted as information-theoretic models of ``quantum spacetimes'' exhibiting exotic phenomena such as superpositions of causal order which are not compatible with classical spacetimes.
This is one of the major reasons why higher-order quantum theory has attracted such attention over the last couple of decades.
In the case of $\StEnv(\C)$, the objects $(P,Q,\eta)$ were given the following interpretation: the positive polarity object $P$ is an \textit{intervention} modelling the space of possible actions an agent could perform at a location in spacetime; the negative polarity object $Q$ is a \textit{context} modelling the space of possible spacetime structures surrounding the agent; and $\eta$ is a pairing $\eta:P\otimes Q\morph{}1$ expressing how the interventions are compatible with the spacetime contexts.

The logic BV, BV-categories and duoidal categories have appeared a few times before in the literature on quantum theory. 
First in work on discrete quantum causal dynamics \cite{blute_quantum_causal_dynamics,blute_quantum_causality,blute_logical_basis} and then later in work on higher-order quantum theory \cite{simmons_bv,hoffreumon} and more concrete models of spacetime \cite{shapiro}.
In these latter works the connectives are given an interpretation in terms of the signalling relations of agents in a spacetime, $\otimes$ modelling non-signalling, $\seq$ modelling one-way signalling and $\parr$ modelling maximal signalling.
Thus the structures available in a BV-category are well-suited for capturing the classical (as opposed to quantum) compositional structure of agents, even in a quantum spacetime.

\subsection{Contributions}
On the surface, it may not be clear whether there are deeper connections between operator spaces and endoprofunctors.
Of course we have made an effort here to present both in such a fashion as to highlight their mathematical similarities: both give ways of arriving at duoidal categories and then BV-categories, and both make use of the Chu construction in differing ways.
The main goal of this article is to answer in the affirmative that there are deeper connections.

We do this by first considering the more general \textit{matricially normed spaces}: operator spaces without the block-diagonal \hyperref[ax:Linfty]{($L^\infty$)} axiom.
We show that matricially normed spaces are precisely the category of Banach space enriched endoprofunctors $\BanProf(\mat)$ over the category $\mat$ of matrices with complex entries.
We then recover the projective and Haagerup tensor products (in their generalised form for matricially normed spaces) and their duoidal interchange as the two tensors on the endomorphism category of a right-adjoint pseudomonoid.
In this case, Day convolution is the projective tensor and the composition of endoprofunctors by the coend is the Haagerup tensor.
In doing so, we demonstrate that these tensor products arise from more general purely categorical considerations.

We then investigate the role played by normalisation to $\BanStProf(\mat)$ in this setting, showing that it restricts to a certain class of strong matricially normed spaces.
A strength on a matricially normed space is, when it exists, unique and an isomorphism and thus restricting $\BanStProf(\mat)$ does not change the two tensor products, but merely permits the expected unit of the projective tensor of operator spaces.
It also has the pleasing property of turning the corepresentable copresheaves into operator spaces (rather than just matricially normed): we show that they are the finite dimensional trace class operator spaces.

We then proceed to recover operator spaces by showing that they are a localisation of $\BanStProf(\mat)$ and thus also of $\BanProf(\mat)$.
We consider two ways of arriving at this localisation, first by capturing the \hyperref[ax:Linfty]{($L^\infty$)} axiom and then by considering the separated objects for the continuation monad $[[-,I],I]$.
This latter method allows us, in the presence of a proper factorisation system and some natural assumptions on some canonical arrows, to give a general construction of a BV-category structure on the localisation of a normal duoidal category to its separated objects.
The additional tensor we gain is, in the case of operator spaces, the injective tensor.

As a final application of these results, we point out that they imply immediately, by the local countable presentably of the category $\ban$ of Banach spaces and contractions, that matricially normed spaces, as a presheaf category, are locally countably presentable both $\ban$-enriched and as an ordinary category.
We then show that the localisation to operator spaces has sufficient properties to show the same is true there, generalising and recovering the result of \cite{lindenhovius}.

\section{Matricially Normed and Operator Spaces}
In this section we give some background on matricially normed and operator spaces and show how to capture the former as an instance of a Banach space enriched endoprofunctor.

\subsection{Matrix Spaces}
\begin{defn}
  We write $\vect$ for the \textbf{category of vector spaces} and linear maps and $\fvect$ for the subcategory of finite dimensional vector spaces.
  Both are symmetric monoidal under the usual tensor product.
\end{defn}

\begin{defn}
  We write $\mat$ for the \textbf{category of matrices} whose objects are the natural numbers and whose morphisms $m\morph{}n$ are $n\times m$ matrices with entries from $\complex$.
  $\mat$ has a symmetric monoidal structure which acts as multiplication on the objects.
  We note it is equivalent to $\fvect$ as a symmetric monoidal category.
\end{defn}

\begin{defn}
  We write $\hilb$ for the \textbf{category of Hilbert spaces} and bounded linear maps equipped with the usual tensor product of Hilbert spaces.
  We write $\fhilb$ for the subcategory of finite dimensional Hilbert spaces which is equivalent as a symmetric monoidal category to $\fvect$.
\end{defn}

\begin{defn}
  Let $X$ be a vector space and $m,n\in\nats$.
  We write $M_{m,n}(X)$ for the vector space consisting of $n\times m$ matrices with entries from $X$, where the vector space operations are given componentwise.
  We call such spaces \textbf{matrix spaces} and write $M_n(X) := M_{n,n}(X)$ for the square matrix spaces.
\end{defn}

\begin{remark}
  Note our convention that $M_{m,n}(X)$ consists of the $n\times m$ matrices is different than the standard choice of $m\times n$.
  We choose this so that it matches with our later convention on the variance on profunctors.
  Of course, neither plays any essential role.
\end{remark}

For any vector space $X$, the family of matrix spaces $M_{m,n}(X)$ can easily be seen to have commuting left and right actions under matrix multiplication by complex matrices.
These actions give linear maps,
\begin{equation*}
  M_{m',m}(\complex) \otimes M_{m,n}(X) \otimes M_{n,n'}(\complex) \morph{} M_{m',n'}(X),
\end{equation*}
so that the family $M_{n,m}(X)$ is a bimodule.
This allows us to assemble the family of matrix spaces $M_{m,n}(X)$ into a functor,
\begin{equation*}
  M_{-,\bl}(X) : \opcat{\mat} \otimes \mat \morph{} \vect,
\end{equation*}
where we view $\mat$ as a $\vect$-enriched category and the tensor product in the previous expression is the enriched tensor of categories---we shall say more about what this means later, for now the reader is safe to put aside these intricacies.

In fact, every functor of this type is naturally isomorphic to a family of matrix spaces.

\begin{prop}\label{prop:matrix_amp_profs}
  Let $P:\opcat{\mat} \otimes \mat \morph{} \vect$.
  Then there exists a vector space $X$ such that $P(m,n) \cong M_{m,n}(X)$ naturally in $m$ and $n$.
\end{prop}

\begin{proof}
  Set $X := P(1,1)$.
  Write $P(f,1)(p) = f\triangleright p$ and $P(1,g)(p) = p \triangleleft g$ for the left and right actions of $P$.
  Note that $\bra{j}\triangleright p \triangleleft \ket{i} \in X$ and we may then define a linear map $\Phi:P(m,n)\morph{} M_{m,n}(X)$ sending $p\in P(m,n)$ to $\Phi(p)_{ij} = \bra{i}\triangleright p \triangleleft \ket{j}$.
  This has an inverse given by the linear map $\Psi:M_{m,n}(X)\morph{} P(m,n)$ acting as,
  \begin{equation*}
    \Psi(x) = \sum_{i=1}^m\sum_{j=1}^n \ket{i} \triangleright x_{ij} \triangleleft \bra{j}
  \end{equation*}
  where we take each entry $x_{ij}\in X=P(1,1)$ and apply the left and right actions by basis elements to view it as an element of $P(m,n)$.
  Then we have,
  \begin{align*}
    \Psi\Phi(p) & = \sum_{i=1}^m\sum_{j=1}^n \ket{i} \triangleright \bra{i}\triangleright p \triangleleft \ket{j} \triangleleft \bra{j} = \sum_{i=1}^m\sum_{j=1}^n \ket{i} \bra{i}\triangleright p \triangleleft \ket{j} \bra{j} \\
    & = \left(\sum_{i=1}^m\ket{i} \bra{i}\right)\triangleright p \triangleleft \left(\sum_{j=1}^n \ket{j} \bra{j} \right) = 1\triangleright p \triangleleft 1 = p,
  \end{align*}
  where we have used both the functoriality and linearity of the actions.
  Conversely,
  \begin{align*}
    [\Phi\Psi(x)]_{kl} & = \bra{k} \triangleright \left( \sum_{i=1}^m\sum_{j=1}^n \ket{i} \triangleright x_{ij} \triangleleft \bra{j} \right) \triangleleft \ket{l} = \sum_{i=1}^m\sum_{j=1}^n  \bra{k} \triangleright \ket{i} \triangleright x_{ij} \triangleleft \bra{j} \triangleleft \ket{l} \\
    & = \sum_{i=1}^m\sum_{j=1}^n  \bra{k} \ket{i} \triangleright x_{ij} \triangleleft \bra{j} \ket{l} = \sum_{i=1}^m\sum_{j=1}^n  \delta_{ki} \triangleright x_{ij} \triangleleft \delta_{jl} = x_{kl},
  \end{align*}
  so we see that $\Phi$ is an isomorphism as claimed.
  We leave it to the reader to check naturality by a straightforward calculation depending again on the functoriality and linearity of the actions.
\end{proof}

Functors of the form $\opcat{\C}\otimes\C\morph{}\cosmos$ are known as $\cosmos$-\textit{profunctors} and are a categorification of bimodules.
There is a canonical notion of morphism between two $\cosmos$-profunctors, namely a $\cosmos$-natural transformation $P\Rightarrow Q$.
We now show these coincide with the natural notion of morphism between families of matrix spaces.


We can turn any $f:X\morph{}Y$ into a natural transformation $\eta^f:M_{-,\bl}(X) \morph{} M_{-,\bl}(Y)$ whose components $\eta^f_{m,n}:M_{m,n}(X) \morph{} M_{m,n}(Y)$ are given by component-wise application of $f$, known as the \textbf{matrix amplification} of $f$.
Naturality of $\eta^f$ is immediate by the linearity of $f$.
Conversely, any natural transformation $\eta:P\Rightarrow Q$ must be essentially of this form.

\begin{prop}\label{prop:underlyingmap}
  Let $P,Q:\opcat{\mat} \otimes \mat \morph{} \vect$ and $\eta:P\Rightarrow Q$.
  Write $X$ and $Y$ for the vector spaces such that $P(m,n) \cong M_{m,n}(X)$ and $Q(m,n) \cong M_{m,n}(Y)$.
  Then there exists a linear map $f:X\morph{}Y$ that completely characterises $\eta$ which is the matrix amplification of $f$.
\end{prop}

\begin{proof}
  $f:X\morph{}Y$ is given by $\eta_{1,1} : P(1,1)\morph{}Q(1,1)$.
  Naturality of $\eta$ gives $\eta_{mn}(\ket{i}\triangleright x \triangleleft \bra{j}) = \ket{i}\triangleright \eta_{11}(x) \triangleleft \bra{j}$ for all $x\in X$.
  Using this and the linearity of $\eta$, it follows for each $x\in M_{m,n}(X)$,
  \begin{equation*}
    (\eta_{m,n}\Psi)(x) = \eta_{m,n} \left(\sum_{i=1}^m\sum_{j=1}^n \ket{i} \triangleright x_{ij} \triangleleft \bra{j} \right) = \sum_{i=1}^m\sum_{j=1}^n \ket{i} \triangleright \eta_{11}(x_{ij}) \triangleleft \bra{j},
  \end{equation*}
  and thus $[(\Phi\eta_{mn}\Psi)(x)]_{ij} = \eta_{11}(x_{ij})$.
\end{proof}

\subsection{Matricially Normed Spaces}
As we have just seen, the bare matrix spaces are equivalent to profunctors $\opcat{\mat}\otimes\mat\morph{}\vect$ with the natural transformations between them characterised by linear maps between the underlying spaces.
We would now like to reformulate matricially normed spaces \cite{effros_matricially} in this language.

\begin{defn}
  Let $X$ be a vector space.
  A (complete) \textbf{matrix norm structure} on $X$ is a family of norms $\{ {\norm{-}}_n : M_n(X) \morph{} \reals^+ \}$ on its matrix spaces such that,
  \begin{itemize}
    \item[(0)]\label{ax:0} $\norm{x\oplus 0}_{m+n} = \norm{x}_n$ for $x\in M_n(X)$ and $0\in M_m(X)$,
    \item[(B)]\label{ax:B} $(M_1(X),\norm{-}_1)$ is a Banach space,
    \item[(C')]\label{ax:C1} $\norm{\alpha x \beta}_n \leq \norm{\alpha} \norm{x}_n \norm{\beta}$ for $\alpha,\beta\in M_n(\complex)$ and $x\in M_n(X)$,
  \end{itemize}
  where $x\oplus y =
    \begin{pmatrix}
      x & 0 \\
      0 & y
    \end{pmatrix}$.
  We call a vector space $X$ equipped with a matrix norm structure a \textbf{matricially normed space}.
\end{defn}


\begin{remark}
  Matricially normed spaces are sometimes defined without the completeness condition \hyperref[ax:B]{(B)} but for us all matricially normed spaces will be complete.
  Such matricially normed spaces have also been called \textit{proto-quantum} spaces, particularly in the coordinate-free approach \cite{helemskii_proto}.
\end{remark}

Given a matricially normed space $X$, it follows that each rectangular matrix space $M_{m,n}(X)$ inherits a norm by embedding it (via any of the obvious embeddings) into a larger square matrix space and that axiom \hyperref[ax:C1]{(C')} continues to hold for these rectangular matrices \cite{effros_matricially},
\begin{itemize}
  \item[(C)]\label{ax:C} $\norm{\alpha x \beta}_{m',n'} \leq \norm{\alpha} \norm{x}_{m,n} \norm{\beta} \text{ for } \alpha \in M_{m',m}(\complex),\beta\in M_{n,n'}(\complex) \text{ and } x\in M_{m,n}(X)$.
\end{itemize}
Indeed, axiom \hyperref[ax:C]{(C)} implies and is implied by \hyperref[ax:0]{(0)} and \hyperref[ax:C1]{(C')}.
Furthermore, it follows from the completeness of $M_1(X)$ that every matrix space $M_{m,n}(X)$ is complete.

While we will not be interested in this section in the class of matricially normed spaces that are operator spaces  we record the following definition for it shall be necessary later.
\begin{defn}
  Let $X$ be a vector space.
  An \textbf{operator space structure} on $X$ is a matrix norm structure that satisfies the additional axiom,
  \begin{itemize}
    \item[($L^\infty$)]\label{ax:Linfty} $\norm{x \oplus y}_{m+n} = \max(\norm{x}_m, \norm{y}_n)$.
  \end{itemize}
  We call a vector space $X$ equipped with an operator space structure an \textbf{operator space}.
\end{defn}

\begin{remark}
  Matricially normed spaces (that are not necessarily complete) and which satisfy axiom \hyperref[ax:Linfty]{($L^\infty$)} have also been called $L^\infty$-matricially normed spaces \cite{effros_matricially} and \textit{quantum} spaces in the coordinate-free approach \cite{helemskii_proto}.
\end{remark}

Like the other axioms of a matricially normed space, by embedding the rectangular spaces into larger square spaces it is possible to show that when the \hyperref[ax:Linfty]{($L^\infty$)} axiom holds for the square spaces then it also holds for the rectangular spaces.
We shall refer to this generalisation also as the \hyperref[ax:Linfty]{($L^\infty$)} axiom.

\begin{example}
  Every $C^\ast$-algebra $A$ has a \textbf{canonical operator space structure}.
  $M_n(A)$ is also a $C^*$-algebra and thus has a unique norm making it such. 
  These norms constitute an operator space structure on $A$.
  In the case that $H$ is a Hilbert space, $M_n(\B(H)) \cong \B(H^n)$ and the norms are the operator norms.
  $\B(H,K)$ also has a canonical operator space structure (even though it is not an algebra) given by noting that $M_n(\B(H,K)) \cong \B(H^n,K^n)$ and equipping these matrix spaces with the operator norms of the latter spaces.
\end{example}

\begin{example}
  Some other instances of the canonical operator space structure are given by the \textbf{row} and \textbf{column operator spaces}.
  Given a Hilbert space $H$ its column operator space $H^c$ is given by identifying $H$ with $\B(\complex,H)$ and equipping it with its canonical operator space structure.
  Similarly, the row operator space $H^r$ is given by $\B(\overline{H},\complex)$ with its canonical operator space structure.
\end{example}

\begin{example}
  For Hilbert spaces $H$ and $K$ we write $S^1(H,K)$ for the space of finite Schatten 1-norm (a.k.a.\ trace class) maps $H\morph{}K$.
  This space inherits a canonical operator space structure we call the \textbf{trace class} operator structure given by taking the inclusion $S^1(H,K) \hookrightarrow \B(K,H)^*$ and inheriting the operator space structure of the latter.
  See \cite{blecher} for more details of this.
\end{example}

\begin{example}
  $\complex$ has a number of matrix norm structures given by equipping each $M_n(\complex)$ with the Schatten $p$-norm \cite{helemskii_proto}.
  We denote these matricially normed spaces $\pcomplex{p}$.
  Note that for $\pcomplex{1}$ each matrix space is equipped with the trace norm, but it is not the canonical trace class operator structure---indeed it is not an operator space.
  $\pcomplex{2}$ equips each matrix space with the Hilbert-Schmidt norm.
  It too is not an operator space.
  Finally, $\pcomplex{\infty}$ equips each matrix space with the operator norm and is the canonical operator space structure on $\complex$, and the only one from the family $\pcomplex{p}$ that is an operator space.
\end{example}

\begin{defn}
  Let $X$ and $Y$ be matricially normed spaces.
  A map $f:X\morph{}Y$ is a linear map between the underlying vector spaces $f:X\morph{}Y$.
  Writing $f_n$ for the $n^\text{th}$-amplification of $f$, we say that $f$ is \textbf{completely bounded} if $\sup_{n\in\mathbb{N}} \norm{f_n}_\text{op} < \infty$, and a \textbf{complete contraction} if $f_n$ is a contraction for all $n\in\nats$.
\end{defn}

\begin{defn}
  We write $\mns$ for the category of matricially normed spaces and complete contractions, $\os$ for the subcategory of operator spaces and complete contractions and $\fos$ for the subcategory of finite dimensional operator spaces and complete contractions.
\end{defn}

\subsection{Matricially Normed Spaces as Profunctors}
We now want to alter the functors $M_{-,\bl}(X)$ to capture the operator space conditions.
In order to do so we will need a category in which we can phrase the necessary analytic properties.
These are lacking from both $\mat$ and $\vect$.
One may reach for the category $\hilb$ but this lacks a number of important properties (in particular, the tensor product is not closed) making it quite a challenging category to work with and certainly not suitable as a cosmos for enriched category theory.
Instead we will be interested in the larger category of Banach spaces which is categorically more well-behaved.

\begin{defn}
  We write $\ban$ for the \textbf{category of Banach spaces} and contractions: linear maps $f:X\morph{}Y$ where $\norm{fx}_Y\leq\norm{x}_X$, $\forall x\in X$.
  This category is a Bénabou cosmos \cite{kelly,adamek_rosicky}: it is locally small, complete, cocomplete and symmetric monoidal closed.
  The tensor product is given by the completed projective tensor product $\projtimes$ with unit object $\complex$.
  The internal hom is the bounded maps $\B(X,Y)$.
\end{defn}

We will now consider enrichment in the category $\ban$, so let us say briefly what this amounts to.
For a category $\C$ to be enriched in the category of Banach spaces and contractions is to say that every hom $\C(a,b)$ is a Banach space, with composition given by a linear contraction,
\begin{equation*}
  \C(a,b) \projtimes \C(b,c) \morph{\circ} \C(a,c),
\end{equation*}
and the identities picked out by a linear contraction,
\begin{equation*}
  \complex \morph{1_a} \C(a,a).
\end{equation*}
When the base of enrichment is symmetric monoidal, as it is here, it is possible to take the tensor product of enriched categories \cite{kelly}.
We will also write $\projtimes$ for this tensor product, and note that enriched tensor of two $\ban$-categories $\C$ and $\D$ has hom Banach spaces given by,
\begin{equation*}
  (\C\projtimes\D) ((c,d),(c',d')) = \C(c,c')\projtimes\D(d,d').
\end{equation*}
For the monoidal category $\C$ to be a $\ban$-monoidal category also requires the tensor product to behave well with the enrichment, in particular the tensor product should be a $\ban$-functor $-\otimes-:\C\projtimes\C\morph{}\C$ and thus the following maps are linear contractions,
\begin{equation}\label{eq:enriched_tensor}
  \C(a,b)\projtimes\C(c,d) \morph{\otimes_{abcd}} \C(a\otimes c,b\otimes d).
\end{equation}

Note that the categories $\ban$, $\mat$ and $\hilb$ all have canonical monoidal enrichments in $\ban$.
In the former case, this is by the standard construction that any cosmos is monoidally enriched in itself, with hom-objects given by the internal hom, in this case the bounded maps $\B(X,Y)$.
In the other cases, the hom-spaces $\mat(m,n)$ and $\B(H,K)$ are clearly Banach spaces when equipped with the operator norm.
In both cases it is not difficult to check that composition and the maps of the form \eqref{eq:enriched_tensor} are contractive \cite{borceux_handbook_vol2}.

From now on when we write $\ban$, $\mat$ and $\hilb$, unless otherwise specified, we are referring to the $\ban$-enriched categories, not to the non-enriched counterparts introduced earlier.
It is worth noting some important distinctions between the enriched categories and their underlying ones.
In the case of $\ban$, its hom Banach spaces are the bounded maps $\B(X,Y)$, the underlying category $\ban_0$ has hom-sets $\ban(\complex,\B(X,Y))$ recovering the contractions $X\morph{}Y$.
For similar reasons, the underlying categories $\mat_0$ and $\hilb_0$ are \textit{not} the ordinary categories introduced earlier but rather $\mat_0$ is equivalent to $\fhilb^c$ the category of finite dimensional Hilbert spaces and contractions and $\hilb_0$ is equivalent to the category $\hilb^{c}$ of Hilbert spaces and contractions.
The ordinary categories $\mat$ and $\hilb$ instead arise by a change of base of enrichment from $\ban$ to $\set$ which forgets the Banach space structure.

It is also worth noting that while the ordinary category $\mat$ is compact closed, this is \textit{not} true of its $\ban$-enriched counterpart.
Compact closure would require an isometric isomorphism,
\begin{equation*}
  \mat(m,n) \cong \mat(1,m\times n),
\end{equation*}
or in other words,
\begin{equation}\label{eq:mat_not_cc}
  \B(\complex^m,\complex^n) \cong \B(\complex,\complex^m\otimes\complex^n),
\end{equation}
where both spaces here are equipped with the operator norm.
There is an isometric isomorphism,
\begin{equation*}
  \B(\complex,\complex^m\otimes\complex^n) \cong HS(\complex^m,\complex^n),
\end{equation*}
with the space of Hilbert-Schmidt maps equipped with their norm.
By considering the identity map $1:n\morph{}n$, it is clear that $\norm{1}_\text{op} = 1$ while $\norm{1}_{HS}=\sqrt{n}$, so there cannot be an isometric isomorphism of the form \eqref{eq:mat_not_cc}.
Thus $\mat$ is not compact closed as a $\ban$-category --- this will be important for the later development.

Consider now a $\ban$-enriched profunctor,
\begin{equation*}
  P:\opcat{\mat}\projtimes\mat \morph{} \ban.
\end{equation*}
Nothing changes about the earlier $\vect$-enriched argument of Proposition \ref{prop:matrix_amp_profs} so we see that $P(m,n) \cong M_{n,m}(X)$ as \textit{vector spaces}.
Now each one of these matrix spaces is equipped with a norm such that it is Banach, and in particular $X:=P(1,1)$ is a Banach space so condition \hyperref[ax:B]{(B)} is immediately satisfied.
By enrichment in $\ban$, the left and right actions of $\mat$ on $\ban$ are given by linear contractions,
\begin{equation*}
  \mat(m',m) \projtimes P(m,n) \projtimes \mat(n,n') \morph{} P(m',n').
\end{equation*}
So if $\alpha:m'\morph{}m$ and $\beta:n\morph{}n'$ are complex matrices and $x\in P(m,n)$, then it follows that $\norm{\alpha x \beta}_{m,n} \leq \norm{\alpha\otimes x \otimes \beta} = \norm{\alpha} \norm{x}_{m',n'} \norm{\beta}$ so that \hyperref[ax:C]{(C)} is also satisfied.

\begin{prop}
  Let $P:\opcat{\mat}\projtimes\mat \morph{} \ban$.
  Then there exists a Banach space $X$ such that $P(m,n)\cong M_{m,n}(X)$, $\ban$-naturally in $m$ and $n$.
\end{prop}
\begin{proof}
  Most is sketched above, we leave the rest to the reader.
\end{proof}

By the previous proposition any functor of the form $P:\opcat{\mat}\projtimes\mat \morph{} \ban$ is equivalent to a matricially normed space and justifies the following definition.

\begin{defn}
  We call a functor of the form $P:\opcat{\mat}\projtimes\mat \morph{} \ban$ a \textbf{matrix amplification profunctor}.
\end{defn}

The $\ban$-natural transformations between matrix amplification profunctors coincide with the complete contractions.

\begin{prop}
  Let $P\cong M_{-,\bl}(X)$ and $Q\cong M_{-,\bl}(Y)$ be matrix amplification profunctors and $\eta^f:P\morph{}Q$ where $f:X\morph{}Y$.
  Then $f$ is a complete contraction.
\end{prop}
\begin{proof}
  This is immediate by enrichment in $\ban$ since each component of $\eta^f$, i.e.\ each matrix amplification of $f$, is a contraction.
\end{proof}

\begin{prop}
  There is an equivalence of $\ban$-categories $\BanProf(\mat) \simeq \mns$.
\end{prop}
\begin{proof}
  This is now clear from the previous propositions.
\end{proof}

\section{The Category of Matrix Amplification Profunctors}

In this section we will study the category of matrix amplification profunctors recovering the projective and Haagerup tensors and their interchange law from categorical considerations.

\subsection{The Duoidal Structure of the Endomorphism Category of a Right-adjoint Pseudomonoid}

To understand the origin of the duoidal structure of the category of matrix amplification profunctors, we will make use of the following Proposition. 

\begin{prop}[\cite{day_algebroids,garner}]
  Let $\B$ be a symmetric monoidal bicategory and $X$ be a right-adjoint pseudomonoid in $\B$.
  Then $\mathsf{End}(X) = [X,X]$ is duoidal.
  If $X$ is symmetric then the convolution tensor on $\mathsf{End}(X)$ is symmetric.
\end{prop}

\newcommand{\mult}{\mathord{
  \begin{tikzpicture} [scale=0.4,transform shape,baseline=-1mm] 

    \def\deltax{0.3} 
    \def\deltay{0.5} 

    \node (mult_label_inl) at (-\deltax,-\deltay) {};
    \node (mult_label_inr) at (+\deltax,-\deltay) {};
    \node (mult_label_out) at (0,+\deltay) {};

    \draw[-] [out=90,in=-180](mult_label_inl) to (0,0);
    \draw[-] [out=90,in=0](mult_label_inr) to (0,0);
    \draw[-] (0,0) to (mult_label_out);

    \node [circle,fill=white,draw,scale=0.9] (mult) at (0,0) {};
  \end{tikzpicture}
}}

\newcommand{\comult}{\mathord{
  \begin{tikzpicture} [scale=0.4,transform shape,baseline=-1mm] 

    \def\deltax{0.3} 
    \def\deltay{0.5} 

    \node (mult_label_inl) at (-\deltax,\deltay) {};
    \node (mult_label_inr) at (+\deltax,\deltay) {};
    \node (mult_label_out) at (0,-\deltay) {};

    \draw[-] [out=-90,in=-180](mult_label_inl) to (0,0);
    \draw[-] [out=-90,in=0](mult_label_inr) to (0,0);
    \draw[-] (0,0) to (mult_label_out);

    \node [circle,fill=white,draw,scale=0.9] (mult) at (0,0) {};
  \end{tikzpicture}
}}

\newcommand{\unit}{\mathord{
  \begin{tikzpicture} [scale=0.4,transform shape,baseline=0.2mm] 

    \def\deltay{0.7} 

    \node (unit_label_out) at (0,+\deltay) {};

    \draw[-] (0,0) to (unit_label_out);

    \node [circle,fill=white,draw,scale=0.9] (mult) at (0,0) {};
  \end{tikzpicture}
}}

\newcommand{\counit}{\mathord{
  \begin{tikzpicture} [scale=0.4,transform shape,baseline=-1.75mm] 

    \def\deltay{0.7} 

    \node (unit_label_out) at (0,-\deltay) {};

    \draw[-] (0,0) to (unit_label_out);

    \node [circle,fill=white,draw,scale=0.9] (mult) at (0,0) {};
  \end{tikzpicture}
}}

Let us now detail the meaning of the previous proposition.
To say that $X$ is a pseudomonoid in the symmetric monoidal bicategory $(\B,\otimes,I)$ is to say that $X$ is equipped with a multiplication 1-cell $\mult:X\otimes X\morph{} X$ and a unit 1-cell $\unit:I\morph{}X$ that are weakly associative and unital.
This means there are invertible 2-cells 

\begin{xlrbox}{mult}
  \begin{tikzpicture}
    \node[mult] {};
  \end{tikzpicture}
\end{xlrbox}

\begin{xlrbox}{left_ass}
  \begin{tikzpicture}
    \node[mult] (m) {};
    \node[mult,anchor=top] at (m.leftleg) {};
    \node[iden,anchor=top] at (m.rightleg) {};
  \end{tikzpicture}
\end{xlrbox}

\begin{xlrbox}{right_ass}
  \begin{tikzpicture}
    \node[mult] (m) {};
    \node[mult,anchor=top] at (m.rightleg) {};
    \node[iden,anchor=top] at (m.leftleg) {};
  \end{tikzpicture}
\end{xlrbox}

\begin{xlrbox}{left_unit}
  \begin{tikzpicture}
    \node[mult] (m) {};
    \node[unit,anchor=top] at (m.leftleg) {};
    \node[iden,anchor=top] at (m.rightleg) {};
  \end{tikzpicture}
\end{xlrbox}

\begin{xlrbox}{right_unit}
  \begin{tikzpicture}
    \node[mult] (m) {};
    \node[unit,anchor=top] at (m.rightleg) {};
    \node[iden,anchor=top] at (m.leftleg) {};
  \end{tikzpicture}
\end{xlrbox}

\begin{xlrbox}{identity}
  \begin{tikzpicture}
    \node[iden] (i) {};
    \node[iden,anchor=top] at (i.bot) {};
  \end{tikzpicture}
\end{xlrbox}

\begin{xlrbox}{bubble}
  \begin{tikzpicture}
    \node[mult] (m) {};
    \node[comult,anchor=leftleg] at (m.leftleg) {};
  \end{tikzpicture}
\end{xlrbox}

\begin{xlrbox}{tube_smoosh}
  \begin{tikzpicture}
    \node[mult] (m) {};
    \node[comult,anchor=bot] at (m.top) {};
  \end{tikzpicture}
\end{xlrbox}

\begin{xlrbox}{identity_double}
  \begin{tikzpicture}
    \node[iden] (i) {};
    \node[iden,anchor=top] at (i.bot) {};
    \node[iden,anchor=top] (i2) at ([xshift=0.4cm]i.top) {};
    \node[iden,anchor=top] at (i2.bot) {};
  \end{tikzpicture}
\end{xlrbox}

\begin{xlrbox}{unit_remove}
  \begin{tikzpicture}
    \node[unit] (u) {};
    \node[counit] at ([yshift=-0.4cm]u) {};
  \end{tikzpicture}
\end{xlrbox}

\begin{xlrbox}{unit_introduce}
  \begin{tikzpicture}
    \node[unit] (u) {};
    \node[counit,anchor=bot] at (u.top) {};
  \end{tikzpicture}
\end{xlrbox}

\begin{xlrbox}{nothing}
  \begin{tikzpicture}
    \node[rectangle,draw,dashed,minimum height = 1cm, minimum width = 1cm] {};
  \end{tikzpicture}
\end{xlrbox}

\begin{xlrbox}{symmetry}
  \begin{tikzpicture}
    \node[mult] (m1) {};
    \node[braid,anchor=lefttop] at (m1.leftleg) {};
  \end{tikzpicture}
\end{xlrbox}

\begin{equation*}
  \begin{tikzcd}
    \xusebox{left_ass} \ar[r,"\alpha",Rightarrow] & \xusebox{right_ass}
  \end{tikzcd}
  \hspace{1cm}
  \begin{tikzcd}
    \xusebox{left_unit} \ar[r,"\lambda",Rightarrow] & \xusebox{identity} & \xusebox{right_unit} \ar[l,"\rho"',Rightarrow]
  \end{tikzcd}
  \hspace{1cm}
  \begin{tikzcd}
    \xusebox{symmetry} \ar[r,"\sigma",Rightarrow] & \xusebox{mult}
  \end{tikzcd}
\end{equation*}
witnessing the associativity, unitality and symmetry of the monoid structure on $X$.
These 2-cells have to satisfy the triangle, pentagon and hexagon coherence conditions familiar from the theory of symmetric monoidal categories.

\begin{example}
  A monoidal category $\C$ is exactly a pseudomonoid in $\Cat$, the 2-category of categories, functors and natural transformations.
  The tensor product functor $-\otimes-:\C\times\C\morph{}\C$ gives the multiplication; the unit object viewed as a functor out of the one-object category $I:1\morph{}\C$ gives the unit; and the associativity and unitality natural isomorphisms $\alpha$, $\lambda$ and $\rho$ give the remainder of the data.
\end{example}

\begin{example}
  A pseudomonoid in $\Prof$ is exactly a \textit{pro}monoidal category.
  This is a category with a profunctorial tensor product $P:\C\times\C\pmorph\C$ and unit $J:1\pmorph\C$.
  Alternatively, this can be understood to be a category $\C$ with a ``virtual'' presheaf-valued tensor product, by currying $P$ into a functor $P:\C\times\C\morph{}[\opcat{\C},\set]$.
\end{example}

To say that a pseudomonoid $X$ in the monoidal bicategory $\B$ is \textit{right-adjoint} is to say that the multiplication and unit on $X$ have right adjoints $\comult:X\morph{}X\otimes X$ and $\counit:X\morph{}I$ respectively, in $\B$.
The adjunction $\mult \dashv \comult$ means there are 2-cells,
\begin{equation*}
  \begin{tikzcd}
    \xusebox{identity_double} \ar[r,"\eta_\otimes",Rightarrow] & \xusebox{tube_smoosh}
  \end{tikzcd},
  \hspace{1cm}
  \begin{tikzcd}
    \xusebox{bubble} \ar[r,"\epsilon_\otimes",Rightarrow] & \xusebox{identity}
  \end{tikzcd},
\end{equation*}
the unit and counit or cap and cup of the adjunction which satisfy the usual triangle or snake equations.
Similarly there are 2-cells,
\begin{equation*} 
  \begin{tikzcd}
    \xusebox{nothing} \ar[r,"\eta_I",Rightarrow] & \xusebox{unit_introduce}
  \end{tikzcd},
  \hspace{1cm}
  \begin{tikzcd}
    \xusebox{unit_remove} \ar[r,"\epsilon_I",Rightarrow] & \xusebox{identity}
  \end{tikzcd},
\end{equation*}
witnessing the adjunction $\unit\dashv \counit$, again satisfying the snake equations.
$\comult$ and $\counit$ now become a pseudocomonoid structure on $X$: the associativity and unitality 2-cells of $(\mult,\unit \, )$ can be pushed along the adjunction to give the coassociativity and counitality 2-cells of $(\comult, \counit \,)$.
Right-adjoint pseudomonoids are also sometimes known as \textit{map monoidales}.

\begin{example}
  Right-adjoint pseudomonoids have a particularly nice interpretation in $\VProf$.
  Any $\cosmos$-monoidal category $(\C,\otimes,I)$ gives rise to a pseudomonoid on $\C$ in $\VProf$ by considering the Yoneda embedding of its monoidal structure in the form of the $\cosmos$-profunctors,
  \begin{equation*}
    \C(-,-\otimes-) : \C\otimes\C \pmorph\C \hspace{1cm} \text{and} \hspace{1cm} \C(-,I):1\pmorph\C.
  \end{equation*}
  Profunctors of this form, that is, of the form $\D(-,F-)$ for some functor $F:\C\morph{}D$, are said to be \textit{representable}.
  Similarly, profunctors of the form $\D(F-,-)$ are \textit{co}representable with the corepresentable profunctors $\C(-\otimes-,-)$ and $\C(I,-)$ giving a pseudocomonoid on $\C$ in $\VProf$.
  This pseudomonoid-pseudocomonoid pair are adjoints since for any functor $F$ there are natural transformations,
  \begin{equation*}
    \C(-,-) \morph{\eta_F} \int^d \D(F-,d)\otimes\D(d,F-) \cong \D(F-,F-), \hspace{1cm} \int^c \D(-,Fc)\otimes\D(Fc,-) \morph{\varepsilon_F} \D(-,-),
  \end{equation*}
  which can be shown to satisfy the snake equations.
  The former is given by applying the functor $F$, the latter by composition in $\D$.
  Thus, any $\cosmos$-monoidal category $\C$ becomes a right-adjoint pseudomonoid in $\VProf$.
  The converse is almost true: adjointness in $\VProf$ implies (co)representability of the profunctors if the category $\C$ is Cauchy complete.
  Restricting to just the Cauchy complete categories, it is true that any right-adjoint pseudomonoid in $\VProf^{\text{Cauchy}}$ is a Cauchy complete $\cosmos$-monoidal category.
\end{example}

Now consider the category $\mathsf{End}(X) = [X,X]$ of a 0-cell $X$ in a monoidal bicategory $\B$.
This category is always monoidal under the 1-cell composition of $\B$, we define,
\begin{equation*}
  (f:X\morph{}X) \seq (g:X\morph{}X) := g\circ f : X\morph{}X.
\end{equation*}
The unit object is $1_X:X\morph{}X$ with the associativity and unitality natural isomorphisms coming from those of 1-cell composition in $\B$.
With the assumption of a pseudomonoid-pseudocomonoid $(m,u,\delta,c)$ on the 0-cell $X$ in $\B$, $\End(X)$ has another tensor product given by convolution,
\begin{equation*}
  (f:X\morph{}X) \star (g:X\morph{}X) := m \circ (f\otimes g) \circ \delta,
\end{equation*}
with unit object $u \circ c$.
The unitality and associativity are inherited from those of the pseudomonoid-pseudocomonoid pair.
In the case that $X$ is a right-adjoint pseudomonoid, there is a distributive law between the two tensor products,
\begin{equation*}
  (f\seq g) \star (h\seq k) = m(gf \otimes kh)\delta \cong m(g\otimes k)(f\otimes h)\delta \morph{\eta_m} m(g\otimes k)\delta m(f\otimes h)\delta = (f\star h) \seq (g\star k).
\end{equation*}

\begin{defn}
  A category $\C$ is \textbf{duoidal} when it is equipped with two tensor products $(\star,I_\star)$ and $(\seq,I_\seq)$ a natural transformation,
  \begin{equation*}
    (P\seq Q) \star (R\seq S) \morph{} (P\star R) \seq (Q\star S),
  \end{equation*}
  and morphisms,
  \begin{equation*}
    I_\star \morph{} I_\seq, \hspace{1cm} I_\seq \star I_\seq \morph{} I_\seq, \hspace{1cm} I_\star \morph{} I_\star \seq I_\star,
  \end{equation*}
  such that a number of coherence conditions hold \cite{aguiar}.
\end{defn}

\subsection{Endoprofunctors}

It is well-known that the $\cosmos$-enriched profunctors $P:\C\pmorph\C$ assemble into a monoidal bicategory $\Prof_\cosmos$ whose 0-cells are the $\cosmos$-categories, 1-cells are the $\cosmos$-profunctors and 2-cells are the $\cosmos$-natural transformations.
Composition of 1-cells in this bicategory is given by taking the \textit{coend},
\begin{equation*}
  (Q\circ P)(Z,X) = \int^Y Q(Z,Y) \otimes P(Y,X).
\end{equation*}
When $\C$ is essentially small, this coend can be computed as a coequaliser,
\begin{equation*}
  \bigsqcup_{Y,Y'\in \C} Q(Z,Y) \otimes \C(Y,Y') \otimes P(Y',X) \rightrightarrows \bigsqcup_{Y\in\C} Q(Z,Y) \otimes P(Y,X) \morph{} \int^Y Q(Z,Y) \otimes P(Y,X),
\end{equation*}
of the two parallel arrows given by the right action $q\triangleleft f$ of $\C$ on $Q$ and the left action $f\triangleright p$ of $\C$ on $P$.

\begin{remark}
  Note that when $\C$ is larger the coend may still exist but not be given by this coequaliser.
  For our purposes it will suffice to consider small $\C$, since we will only be interested in profunctors $\mat\pmorph\mat$ and $\mat$ is small, guaranteeing that the aforementioned coequaliser exists.
  Equally, a coordinate-free approach replacing $\mat$ by $\fvect$, which we do not pursue here, also permits calculating this coend as the coequaliser since $\fvect$ is essentially small.
\end{remark}

For instance, when $\cosmos = \vect$, the coproduct is the direct sum and coequalisers are quotient spaces so the coend can be written as,
\begin{equation*}
  (Q\circ P)(Z,X) = \left( \bigoplus_{Y\in \C} Q(Z,Y)\otimes P(Y,X) \right) \Bigg/ W,
\end{equation*}
where $W$ is the subspace generated by the relations $q\triangleleft f \otimes p \sim q \otimes f\triangleright p$.

For $\cosmos=\ban$, the coproduct is the $\ell^1$-direct sum and coequalisers are given by quotienting by closed subspaces \cite{netzer_fritz}, so that the coend is given by the following space,
\begin{equation*}
  (Q\circ P)(Z,X) = \left( \bigoplus_{Y\in \C}^{\ell^1} Q(Z,Y)\otimes P(Y,X) \right) \Bigg/ \overline{W},
\end{equation*}
equipped with the quotient norm.
Here $\overline{W}$ is the closed subspace generated by the relations $q\triangleleft f \otimes p \sim q \otimes f\triangleright p$.
Thus the $\ban$-coend is related to the $\vect$-coend by a standard completion process which is sometimes useful in calculations.

We will also make use of the end of a $\ban$-profunctor, this being formally dual to the coend, can be calculated (when $\C$ is essentially small) by an equaliser, 
\begin{equation*}
  \int_X P(X,X) \morph{} \bigoplus_{X\in\C}^{\ell^\infty} P(X,X) \rightrightarrows \bigoplus_{X,Y\in\C}^{\ell^\infty} \B(\C(X,Y),P(X,Y)),
\end{equation*}
where the parallel arrows are given by the transposes of the right and left actions given by the profunctor.
The resulting Banach space is given by,
\begin{equation*}
  \int_X P(X,X) = \left\{ (p_X)_X \in \bigoplus_{X\in\C}^{\ell^\infty} P(X,X) \ \middle| \ \forall f:X\morph{}Y \ \text{in} \ \C, \, f p_X = p_Y f \right\},
\end{equation*}
equipped with the norm inherited from the $\ell^\infty$-direct sum, namely $\norm{(p_X)_X} = \sup_X \norm{p_X}$.

Now we can consider the bicategory $\BanProf$ of $\ban$-enriched categories and profunctors.
Within this bicategory there is the hom $\ban$-category $\mathsf{End}(\mat) = \BanProf(\mat)$ whose hom-objects are the Banach spaces of $\ban$-endoprofunctors $\mat\pmorph\mat$ and whose morphisms are the $\ban$-natural transformations on these.
Since $\mat$ is a symmetric pseudomonoid in $\BanProf$, it is immediate that $\BanProf(\mat)$ is a duoidal category (see the discussion of the previous subsection). 
We shall characterise these tensors in a moment, but before then we proceed to characterise a number of important matrix amplification profunctors.

\begin{prop}\label{prop:identity}
  We have
  \begin{equation*}
    \xusebox{identity} \ \ \cong \ \pcomplex{\infty},
  \end{equation*}
  that is, $\complex$ equipped with its canonical operator space structure.
\end{prop}
\begin{proof}
  The identity profunctor is the hom-profunctor $\mat(-,\bl)$.
  Its underlying space is $\mat(1,1) \cong \complex$.
  The homs of $\mat$ as a $\ban$-category are equipped with the operator norms, which is the canonical operator space structure on $\complex$.
\end{proof}

\begin{xlrbox}{column_space}
  \begin{tikzpicture}
    \node[mult] (m) {};
    \node[representable,anchor=north] at (m.rightleg) {$n$};
    \node[iden, anchor=top,yscale=0.5] at (m.leftleg) {};
  \end{tikzpicture}
\end{xlrbox}

\begin{prop}\label{prop:column_space}
  We have
  \begin{equation*}
    \xusebox{column_space} \ \cong \ \complex^n_c,
  \end{equation*}
  the column operator space on $\complex^n$.
\end{prop}
\begin{proof}
  The underlying space of the left-hand profunctor is $\mat(1,1\times n) \cong \B(\complex,\complex^n)$.
  Evaluating the profunctor at $(l,m)$ gives the matrix spaces $\mat(l,m\times n)$ which are equipped with the operator norm.
  This is the canonical operator structure giving rise to the column operator space $\complex^n_c$.
\end{proof}

\begin{xlrbox}{row_space}
  \begin{tikzpicture}
    \node[comult] (c) {};
    \node[representable,anchor=south] at (c.rightleg) {$n$};
    \node[iden, anchor=bot,yscale=0.5] at (c.leftleg) {};
  \end{tikzpicture}
\end{xlrbox}

\begin{prop}\label{prop:row_space}
  We have
  \begin{equation*}
    \xusebox{row_space} \ \cong \ \complex^n_r,
  \end{equation*}
  the row operator space on $\complex^n$.
\end{prop}
\begin{proof}
  The proof mirrors the last: the underlying space is $\mat(1\times n,1) \cong \B(\complex^n,\complex)$, while evaluating the profunctor at $(l,m)$ gives the matrix spaces $\mat(l\times n,m)$ which are equipped with the operator norm.
\end{proof}

\begin{prop}
  We have
  \begin{equation*}
    \xusebox{unit_remove} \ \ \cong \ \pcomplex{1},
  \end{equation*}
  the matricially normed space given by equipping the matrix spaces $M_{m,n}(\complex)$ with the Schatten 1-norm (trace norm).
\end{prop}
\begin{proof}
  The left-hand profunctor is,
  \begin{equation*}
    P(-,\bl) := \mat(-,1) \projtimes \mat(1,\bl),
  \end{equation*}
  which has underlying space $P(1,1) = \complex \projtimes \complex \cong \complex$.
  For $A\in P(m,n)$ the norm is given by,
  \begin{equation*}
    \norm{A}_{\pi} = \inf \left\{ \sum_{i=1}^k \norm{x_i} \norm{y_i} : A = \sum_{i=1}^k \ket{x_i} \bra{y_i} \ \text{with} \ \ket{x_i}\in(\complex^m)^*, \bra{y_i}\in\complex^n \right\}.
  \end{equation*}
  For any decomposition of $A$ we have,
  \begin{equation*}
    \norm{A}_1 \leq \sum_{i=1}^k \norm{x_i \otimes y_i}_1 = \sum_{i=1}^k \norm{x_i} \norm{y_i}
  \end{equation*}
  so that $\norm{A}_1\leq\norm{A}_\pi$.

  Take the singular value decomposition of $A$ to get $A=U\Sigma V^\dag$ where $U$ and $V$ are unitary and $\Sigma = \text{diag}(\sigma_i)_{i=1}^{\min(m,n)}$ with $\sigma_i\in \reals^+$.
  This gives a decomposition of $A$,
  \begin{equation*}
    A = U \left( \sum_{i=1}^{\min{m,n}} \sigma_i \ket{i} \bra{i} \right) V^\dag = \sum_{i=1}^{\min{m,n}} \sigma_i U \ket{i} \bra{i} V^\dag,
  \end{equation*}
  which has cost,
  \begin{equation*}
    \sum_{i=1}^{\min{m,n}} \sqrt{\bra{i} U^\dag \sigma_i \sigma_i U \ket{i} \bra{i} V^\dag V \ket{i}} = \sum_{i=1}^{\min{m,n}} \sigma_i = \tr(|A|) = \norm{A}_1,
  \end{equation*}
  so that this decomposition achieves the lower bound.
\end{proof}

So, $\BanProf(\mat)$, being the endomorphism category of the right-adjoint pseudomonoid $\mat$ in $\BanProf$ is immediately a duoidal category.
We now proceed to characterise these tensor products.

\subsection{Day Convolution and the Projective Tensor}
The Day convolution tensor of the category $\psh{\C}$ has a well-known universal property which can be stated in a number of ways, but for us it will be most useful to note that it is characterised by the following natural isomorphism,
\begin{equation*}
  \psh{\C}(F\star G, H) \cong \psh{\opcat{\C}\otimes\C}(F\overline{\otimes} G, H\circ\otimes),
\end{equation*}
where the external tensor $-\overline{\otimes}-:\psh{\C}\otimes\psh{\C} \morph{}\psh{\opcat{\C}\otimes\C}$ is given by $(F\overline{\otimes}G)(c,d) := F(c)\otimes G(d)$.
To see this we can calculate,
\begin{align*}
  \psh{\C}(F\star G, H) & \cong \cosmos\text{-Nat}\left(\int^{cd} \C(-,c\otimes d)\otimes Fc\otimes Gd , H-\right) \\
  & \cong \int_b \cosmos \left( \int^{cd} \C(b,c\otimes d)\otimes Fc\otimes Gd , Hb \right) \\
  & \cong \int_{bcd} \cosmos \big( \C(b,c\otimes d)\otimes Fc\otimes Gd , Hb \big) \\
  & \cong \int_{cd} \cosmos \left( Fc \otimes Gd, \int_b \cosmos \big( \C(b,c\otimes d), Hb \big) \right) \\
  & \cong \int_{cd} \cosmos \big( Fc \otimes Gd, H(c\otimes d) \big) \\
  & \cong \psh{\opcat{\C}\otimes\C}(F\overline{\otimes} G, H\circ\otimes).
\end{align*}

Thus, in the case of matrix amplification profunctors, to give a $\ban$-natural transformation $P\star Q\morph{} R$ is to give a $\ban$-natural transformation,
\begin{equation*}
  P(k,l)\projtimes Q(m,n) \morph{\eta} R(k\times m, l\times n).
\end{equation*}
By definition, each component of this natural transformation is contractive and thus the overall map between matricially normed spaces is completely contractive.
Furthermore, since the projective tensor product of Banach spaces represents bounded, and in this case contractive, bilinear maps, it is immediate that,
\begin{equation*}
  \norm{\eta(p,q)} \leq \norm{p}\norm{q}, \quad \text{for all } p\in P(k,l), q\in Q(m,n).
\end{equation*}
This makes $\eta$ jointly completely contractive and $P \star Q$ the object that represents such maps.
This is the well-known universal property of the projective tensor product of operator spaces.

\begin{defn}\cite{helemskii_proto,blecher}
  Let $X, Y$ and $Z$ be matricially normed spaces and $f:X\times Y\morph{} Z$ be a bilinear map.
  We say that $f$ is \textbf{jointly completely bounded} if there exists $K>0$ such that,
  \begin{equation*}
    \norm{f(x_{ij},y_{kl})} \leq K \norm{x_{ij}} \norm{y_{kl}}, \quad \text{for all } m,n\in\nats, x_{ij}\in M_m(X), y_{kl} \in M_n(Y),
  \end{equation*}
  and \textbf{jointly completely contractive} when $K\leq 1$.
  The \textbf{projective tensor product} of matricially normed spaces $X$ and $Y$ is a matricially normed space $X\projtimes Y$ and a jointly completely contractive map $X\times Y\morph{} X\projtimes Y$ such that for any jointly completely contractive map $f:X\times Y\morph{}Z$ there exists a unique completely contractive map $\bar{f}:X\projtimes Y\morph{}Z$ such that the following diagram commutes.
  \begin{equation*}
    \begin{tikzcd}
      X \times Y \ar[r,"f"] \ar[d] & Z \\
      X \projtimes Y \ar[ru,"\bar{f}"',dashed] &
    \end{tikzcd}
  \end{equation*}
  The norms on the projective tensor product can be characterised.
  There is a norm on $M_n(X\otimes Y)$ given by considering for each $v\in M_n(X\otimes Y)$,
  \begin{equation*}
    \norm{v}_\pi := \inf\left\{ \sum_{i=1}^N \norm{\alpha_i} \norm{x_i}_{p_i} \norm{y_i}_{q_i} \norm{\beta_i} \right\} 
  \end{equation*}
  where the infimum is taken over all decompositions,
  \begin{equation*}
    v = \sum_{i=1}^N \alpha_i(x_i\otimes y_i)\beta_i
  \end{equation*}
  with 
  \begin{equation*}
    \alpha_i\in M_{n,p_i q_i}, x_i\in M_{p_i}(X), \\ y_i\in M_{q_i}(Y), \beta_i\in M_{p_i q_i,n} \text{ and } \forall i, \ p_i,q_i\in \nats.
  \end{equation*}
  The completion of $X\otimes Y$ with respect to this norm is $X\projtimes Y$.
  In the case that $X$ and $Y$ are operator spaces, the norm $\norm{-}_\pi$ is equal to its more familiar expression:
  \begin{equation*}
    \norm{v}_\pi = \inf\left\{ \norm{\alpha} \norm{x}_p \norm{y}_q \norm{\beta} \right\},
  \end{equation*}
  where the infimum is taken over all decompositions,
  \begin{equation*} 
    v = \alpha(x\otimes y)\beta,
  \end{equation*}
  with 
  \begin{equation*} 
    \alpha\in M_{n,pq}, x\in M_p(X), y\in M_q(Y), \\ \beta\in M_{pq,n} \text{ and } p,q\in \nats.
  \end{equation*}
  The projective tensor product of two operator spaces in the matricially normed sense is therefore the usual projective tensor.
\end{defn}

\begin{remark}
  The norm $\norm{-}_\pi$ and projective tensor product $\projtimes$ were notated $\norm{-}_\mathrm{pop}$ and $\poptimes$ in \cite{helemskii_proto}.  
\end{remark}

While it is well-known that the unit object for the projective tensor product of operator spaces is $\pcomplex{\infty}$, this is \textit{not} the case when it is considered on the category of all matricially normed spaces.
Here, it is, in fact, given by $\pcomplex{1}$ which is not an operator space but merely matricially normed.
We will return to the issue of the unit of this tensor in the next section to show how the usual unit arises by normalisation of $\BanProf(\mat)$.

\begin{thm}\label{thm:day_projective}
  The convolution tensor $\star$ of $\BanProf(\mat)$ acts as the projective tensor product of matricially normed spaces.
\end{thm}

\begin{proof}
  This follows immediately by unpacking the universal property of Day convolution and comparing it with that of the projective tensor, see the earlier discussion.
\end{proof}

Day convolution is well-known to give a closed monoidal structure on the presheaf category and thus the projective tensor product is closed with internal hom,
\begin{equation*}
  [P,Q](-,\bl) = \int_{m,n} \B\big( P(m,n), Q(m\times-,n\times\bl) \big).
\end{equation*}
The underlying space is
\begin{equation*}
  [P,Q](1,1) = \int_{m,n} \B\big( P(m,n), Q(m,n) \big),
\end{equation*}
which consists of the completely bounded maps $P\morph{}Q$, recovering the known internal hom of the projective tensor $[P,Q] \cong \text{CB}(P,Q)$.

\subsection{The Coend and Haagerup Tensor}

Our aim in this section will be to characterise the sequencing tensor of matrix amplification profunctors in much the same way as for the Day convolution.
To this end, let us now consider a natural transformation of the form $\eta:P\seq Q\morph{} R$, that is,
\begin{equation*}
  \eta : \int^n Q(-,n) \projtimes P(n,\bl) \morph{} R(-,\bl).
\end{equation*}
To give this map is to give a family,
\begin{equation*}
  \eta_n : Q(-,n) \projtimes P(n,\bl) \morph{} R(-,\bl),
\end{equation*}
dinaturally in $n$.
Identifying the matrix amplification profunctors with their matrix spaces over base spaces $X$, $Y$ and $Z$, say, we see that the components of these natural transformations give a family,
\begin{equation*}
  \eta_{nkl} : M_{k,n}(X) \projtimes M_{n,l}(Y) \morph{} M_{k,l}(Z),
\end{equation*}
natural in $k$ and $l$ and dinatural in $n$, or in other words a family of  bilinear and contractive maps,
\begin{equation*}
  \eta_{nkl}' : M_{k,n}(X) \times M_{n,l}(Y) \morph{} M_{k,l}(Z).
\end{equation*}
The underlying map of $\eta$ is given by 
\begin{equation*}
  \eta_{11} : \int^n Q(1,n) \projtimes P(n,1) \morph{} R(1,1).
\end{equation*}
which determines all the other components (see Proposition \ref{prop:underlyingmap}).
In fact, $\eta_{11}$ is determined by,
\begin{equation*}
  f:= \eta_{111}' : X\times Y\morph{}Z.
\end{equation*}
To see this, writing $f_n := \eta_{n11}'$, consider the coordinate inclusions $\iota_i:1\morph{}n$ and note that by dinaturality in $n$ we have for each $i=1,\dots, n$,
\begin{equation*}
  f_n(x,\iota_i y ) = f(x\iota_i, y ) = f(x_i,y),
\end{equation*}
where $x\in M_{1n}(X)$ and $y\in Y$.
Similarly, by considering the coordinate projections $\pi_i:n\morph{}1$, we have for each $i=1,\dots, n$,
\begin{equation*}
  f_n(x \pi_i, y ) = f(x,\pi_i y ) = f(x,y_i),
\end{equation*}
where $x\in X$ and $y\in M_{n1}(Y)$.
Using either of these identities, we pick the first one, we can conclude,
\begin{equation*}
  f_n(x,y) = \sum_{i=1}^n f_n(x,\iota_i y) = \sum_{i=1}^n f(x_i,y_i),
\end{equation*}
where $x\in M_{1n}(X)$ and $y\in M_{n1}(Y)$, so that indeed each $f_n$ is determined by $f$ as claimed.
It is now straightforward to see that a general component $\eta_{nkl}'$ acts as,
\begin{equation}\label{eq:haagerup_maps}
  (x,y) \mapsto \left[ \sum_{k=1}^n f(x_{ik},y_{kj}) \right]_{ij}
\end{equation}
where $x\in M_{kn}(X)$ and $y\in M_{nl}(Y)$.
To check that these components are dinatural in $n$ is straightforward by bilinearity,
\begin{equation*}
  \left[ \sum_{k=1}^n f\left(x_{ik}, \sum_{l=1}^m a_{kl} y_{lj}\right) \right]_{ij} = \left[ \sum_{l=1}^m f\left( \sum_{k=1}^n x_{ik} a_{kl}, y_{lj}\right) \right]_{ij}.
\end{equation*}

Thus we have seen that a natural transformation $\eta:P\seq Q\morph{}R$ is equivalent to giving a bilinear map $f:X\times Y\morph{} Z$ on the underlying spaces $X,Y$ and $Z$, such that the bilinear maps \eqref{eq:haagerup_maps} are completely contractive.
The coend has the universal property that it wraps up all this data into one morphism.
This property of the coend is now recognisable as that of the Haagerup tensor of matricially normed spaces.

\begin{defn}\cite{blecher,effros_matricially}
  Let $X, Y$ and $Z$ be matricially normed spaces and $f:X\times Y\morph{} Z$ be a bilinear map.
  We say that $f$ is \textbf{completely bounded} if the maps \eqref{eq:haagerup_maps} are uniformly bounded, and \textbf{completely contractive} when each is contractive.
  The \textbf{Haagerup tensor product} of matricially normed spaces $X$ and $Y$ is a matricially normed space $X\htimes Y$ and a completely contractive map $X\times Y\morph{} X\htimes Y$ such that for any completely contractive map $f:X\times Y\morph{}Z$ there exists a unique completely contractive map $\bar{f}:X\htimes Y\morph{}Z$ such that the following diagram commutes.
  \begin{equation*}
    \begin{tikzcd}
      X \times Y \ar[r,"f"] \ar[d] & Z \\
      X \htimes Y \ar[ru,"\bar{f}"',dashed] &
    \end{tikzcd}
  \end{equation*}
  The norms on the Haagerup tensor can be characterised and are given, for each $v\in M_n(X\otimes Y)$,
  \begin{equation*}
    \norm{v}_h := \inf\left\{ \sum_{i=1}^N \norm{x^{(i)}} \norm{y^{(i)}} \right\},
  \end{equation*}
  where the infimum is taken over all decompositions,
  \begin{equation*}
    v = \sum_{i=1}^N x^{(i)} \odot y^{(i)},
  \end{equation*}
  where,
  \begin{equation*}
    \forall i, \ x^{(i)} \in M_{n,p_i}(X), y^{(i)} \in M_{p_i,n}(Y), \text{ for some } p_i\in\nats,
  \end{equation*}
  and the ``matrix product'' is given by,
  \begin{equation*}
    (x^{(i)} \odot y^{(i)})_{l,m} = \sum_{k=1}^{p_i} x^{(i)}_{l,k} \otimes y^{(i)}_{k,m}.
  \end{equation*}
  In the case that $X$ and $Y$ are operator spaces, the Haagerup norm is equal to its more familiar expression,
  \begin{equation*}
    \norm{v}_h := \inf\left\{ \norm{x} \norm{y} \right\},
  \end{equation*}
  where the infimum is taken over all decompositions,
  \begin{equation*}
    v = x \odot y, \text{ with }
    x \in M_{n,p}(X), y \in M_{p,n}(Y), \text{ for some } p\in\nats.
  \end{equation*}
  The Haagerup tensor product of two operator spaces in the matricially normed sense is therefore the usual Haagerup tensor.
\end{defn}

\begin{thm}\label{thm:sequencing_haagerup}
  The sequencing tensor $\seq$ of $\BanProf(\mat)$ acts as the Haagerup tensor product of matricially normed spaces.
\end{thm}

\begin{proof}
  Follows by unpacking the universal property of the coend, see earlier discussion.
\end{proof}

The coend is also known to be biclosed with left and right internal homs given by,
\begin{equation*}
  [Q,R]^r(m,n) = \int_k \B(Q(n,k),R(m,k)), \qquad [Q,R]^l(m,n) = \int_k \B(Q(k,m),R(k,n)),
\end{equation*}
therefore the Haagerup tensor on the category of matricially normed spaces is also biclosed.
We do not know if this has been noted in the literature before.

\section{The Category of Strong Matrix Amplification Profunctors}

Let us now return to the issue of the unit $\pcomplex{\infty}$ of the projective tensor product, that is, of Day convolution.
This can be altered to be the more usual unit $\pcomplex{1}$ of operator spaces by passing the category of \textit{strong} matrix amplification profunctors.

\begin{defn}
  Let $P:C\pmorph C$ be a $\cosmos$-profunctor.
  $P$ is \textbf{strong} when it is equipped with a $\cosmos$-natural transformation,
  \begin{equation}\label{eq:strength}
    \zeta:P(a,b) \morph{} \int_c P(c\otimes a,c\otimes b),
  \end{equation}
  satisfying two coherence conditions making $\zeta$ associative and unital \cite{tambara,pastro_street}.
  A natural transformation $P\Rightarrow Q$ is \textbf{strong} when it commutes with the strengths of $P$ and $Q$.
\end{defn}

In the case of a matrix amplification profunctor $P(-,\bl)\cong M_{-,\bl}(X)$, a strength takes the following form,
\begin{equation*}
  \zeta: M_{-,\bl}(X) \morph{} \int_n M_{n-,n\bl}(X),
\end{equation*}
which we note is equivalent to giving a family of morphisms,
\begin{equation*}
  \zeta_{nkl}: M_{k,l}(X) \morph{} M_{nk,nl}(X),
\end{equation*}
natural in $k$ and $l$ and dinatural in $n$.
Strengths for matrix amplification profunctors have a simple characterisation.

\begin{prop}\label{prop:strength}
  A matrix amplification profunctor $P\cong M_{-,\bl}(X)$ permits a strength $\zeta$ precisely when for every $n,k,l\in\nats$ and $x\in M_{kl}(X)$ we have $\norm{x^{\oplus n}} = \norm{x}$ where $x^{\oplus n} = \mathrm{diag}(x)$.
  In this case $\zeta$ is unique and an isomorphism, and $\zeta_{nkl}$ acts as $x \mapsto 1_n\otimes x$ where $x\in M_{kl}(X)$.
\end{prop}
\begin{proof}
  Consider the coordinate injections $\ket{i}:1\morph{}n$ and projections $\bra{i}:n\morph{}1$ and the map $M_{nk,nl}(X)\morph{}M_{k,l}(X)::1_n\otimes x \mapsto (\bra{i}\otimes 1)\triangleright(1_n\otimes x)\triangleleft(\ket{i}\otimes 1) = x$ to see that we always have,
  \begin{equation*}
    \norm{x} \leq \norm{\bra{i} \otimes 1} \norm{1_n\otimes x} \norm{\ket{i} \otimes 1} = \norm{1_n\otimes x} = \norm{x^{\oplus n}},
  \end{equation*}
  by axiom \hyperref[ax:C]{(C)}.

  Now consider the family $\zeta_{nkl}$ and note that by the unitality of the strength we have $\zeta_{1kl}=1$ for all $k,l$.
  We then use the coordinate projections and the dinaturality in $n$ to establish that $x\triangleleft(\bra{i}\otimes 1)=\zeta_{1kl}(x)\triangleleft(\bra{i}\otimes 1) = (\bra{i}\otimes 1)\triangleright\zeta_{nkl}(x)$.
  Thus,
  \begin{align*} 
    1_n\otimes x & = \sum_{i=1}^n \ket{i}\bra{i} \otimes x = \sum_{i=1}^n (\ket{i}\otimes 1)\triangleright x \triangleleft (\bra{i}\otimes 1) \\
    & = \sum_{i=1}^n (\ket{i}\otimes 1)\triangleright(\bra{i}\otimes 1)\triangleright\zeta_{nkl}(x) = \left( \sum_{i=1}^n \ket{i}\bra{i} \otimes 1 \right) \triangleright \zeta_{nkl}(x) = \zeta_{nkl}(x),
  \end{align*}
  as claimed.
  Since $\zeta$ must be completely contractive (by enrichment in $\ban$) we can conclude $\norm{1_n\otimes x}_{nk,nl} \leq \norm{x}_{k,l}$, which together with the converse bound gives the claimed $\norm{x^{\oplus n}} = \norm{x}$.
  
  Now consider,
  \begin{equation*}
    \int_n P(nk,nl) = \left\{ (x_n)_n \in \bigoplus_{n\in\nats}^{\ell^\infty} P(nk,nl) \ \middle| \ \forall f:n\morph{}m \ \text{in} \ \mat, \, (f\otimes 1) \triangleright x_n = x_m \triangleleft (f \otimes 1) \right\},
  \end{equation*}
  and take a sequence $(x_n)_n$ of this Banach space.
  The element $x_1$ determines the rest of the sequence because,
  \begin{equation*}
    x_n = \left( \sum_{i=1}^n \ket{i}\bra{i} \otimes 1 \right) \triangleright x_n = \sum_{i=1}^n (\ket{i}\bra{i} \otimes 1)\triangleright x_n = \sum_{i=1}^n (\ket{i}\otimes 1)\triangleright x_1 \triangleleft (\bra{i}\otimes 1) = 1_n \otimes x_1,
  \end{equation*}
  and we also see $\norm{x_n} \leq \norm{1_n \otimes x_1} = \norm{x_1^{\oplus n}}$ by axiom \hyperref[ax:C]{(C)}.
  So when $P$ permits a strength, there exists a natural transformation $\int_n P(nk,nl) \morph{} P(k,l) :: (x_n)_n \mapsto x_1$, which is a complete contraction because $\norm{x_1} = \norm{x_1^{\oplus n}} = \sup_n \norm{x_n} = \norm{(x_n)_n}$ for every $k$ and $l$.
  Clearly this map gives an inverse to the strength $\zeta$, which is therefore an isometric isomorphism.
\end{proof}

A strength for a profunctor $P:\C\morph{}\C$ has another presentation in terms of an action by the monoidal category $\C$ making them algebras for a certain promonad \cite{pastro_street}.
To give the $\cosmos$-natural transformation $\zeta$ of \eqref{eq:strength} satisfying the associativity and unitality coherences is equivalently to give a $\cosmos$-natural transformation,
\begin{equation*}
  \xi : \int^{abc} \C(-,a\otimes b)\otimes P(b,c) \otimes \C(a\otimes c,\bl) \morph{} P(-,\bl),
\end{equation*}
satisfying analogous associativity and unitality coherences.
In this form, the unique strength (when it exists) for a matrix amplification profunctor is also an isomorphism.

\begin{xlrbox}{P}
  \begin{tikzpicture}
    \node[tube,top,bot,blue] (P) {};
    \begin{pgfonlayer}{nodelayer}
			\node[label] (x) at (P.center) {$x$};
		\end{pgfonlayer}
		\begin{pgfonlayer}{strings}
			\draw (x) to (P.top) {};
      \draw (x) to (P.bot) {};
		\end{pgfonlayer}
  \end{tikzpicture}
\end{xlrbox}

\begin{xlrbox}{P2}
  \begin{tikzpicture}
    \node[tube,bot,blue] (P) {};
    \node[pants,top,anchor=rightleg] (p) at (P.top) {};
    \node[end_dot,blue] at (p.rightleg) {};
    \node[end_dot] at (p.leftleg) {};
    \node[copants,bot,anchor=rightleg] (c) at (P.bot) {};
    \node[bowl] at (p.leftleg) {};
    \node[cobowl] at (c.leftleg) {};
    \begin{pgfonlayer}{nodelayer}
			\node[label] (x) at (P.center) {$x$};
		\end{pgfonlayer}
		\begin{pgfonlayer}{strings}
			\draw (x) to (P.top) to[out=90,in=-90] (p.belt) {};
      \draw (x) to (P.bot) to[out=-90,in=90] (c.belt) {};
		\end{pgfonlayer}
  \end{tikzpicture}
\end{xlrbox}

\begin{xlrbox}{P3}
  \begin{tikzpicture}
    \node[tube,bot,blue] (P) {};
    \node[pants,top,anchor=rightleg] (p) at (P.top) {};
    \node[end_dot,blue] at (p.rightleg) {};
    \node[end_dot] at (p.leftleg) {};
    \node[tube,bot,anchor=top] (t) at (p.leftleg) {};
    \node[copants,bot,anchor=leftleg] at (t.bot) {};
    \begin{pgfonlayer}{nodelayer}
			\node[label] (x) at (P.center) {$x$};
		\end{pgfonlayer}
		\begin{pgfonlayer}{strings}
			\draw (x) to (P.top) to[out=90,in=-90] (p.belt) {};
      \draw (x) to (P.bot) to[out=-90,in=90] (c.belt) {};
		\end{pgfonlayer}
  \end{tikzpicture}
\end{xlrbox}

\begin{xlrbox}{comb1}
  \begin{tikzpicture}
    \node[pants,top] (p) {};
    \node[tube,bot,blue,anchor=top] (P) at (p.rightleg) {};
    \node[end_dot,blue] at (p.rightleg) {};
    \node[end_dot] at (p.leftleg) {};
    \node[tube,bot,anchor=top] (t) at (p.leftleg) {};
    \node[copants,bot,anchor=leftleg] (c) at (t.bot) {};
    \begin{pgfonlayer}{nodelayer}
			\node[label] (x) at (P.center) {$x$};
      \node[label] (g) at (c.center) {$g$};
      \node[label] (h) at (p.center) {$h$};
		\end{pgfonlayer}
		\begin{pgfonlayer}{strings}
			\draw (x) to (P.top) to[out=90,in=-20] (h) to (p.belt) {};
      \draw (x) to (P.bot) to[out=-90,in=20] (g) to (c.belt) {};
      \draw (g) to[out=160,in=-90] (c.leftleg) to (p.leftleg) to[out=90,in=-160] (h) {};
		\end{pgfonlayer}
  \end{tikzpicture}
\end{xlrbox}

\begin{xlrbox}{comb2}
  \begin{tikzpicture}
    \node[pants,top] (p) {};
    \node[tube,blue,yscale=1.3,anchor=top] (P) at (p.rightleg) {};
    \node[end_dot,blue] at (P.bot) {};
    \node[end_dot,blue] at (p.rightleg) {};
    \node[end_dot] at (p.leftleg) {};
    \node[tube,anchor=top,yscale=1.3] (t) at (p.leftleg) {};
    \node[end_dot] at (t.bot) {};
    \node[copants,bot,anchor=leftleg] (c) at (t.bot) {};
    \begin{pgfonlayer}{nodelayer}
			\node[label] (x) at (P.center) {$x$};
      \node[label] (g) at (c.center) {$g$};
      \node[label] (h) at (p.center) {$h$};
      \node[label] (i1) at ([yshift=1.5mm]t.center) {$i$};
      \node[label] (i2) at ([yshift=-1.5mm]t.center) {$i$};
		\end{pgfonlayer}
		\begin{pgfonlayer}{strings}
			\draw (x) to (P.top) to[out=90,in=-20] (h) to (p.belt) {};
      \draw (x) to (P.bot) to[out=-90,in=20] (g) to (c.belt) {};
      \draw (g) to[out=160,in=-90] (c.leftleg) to (i2) {};
      \draw (i1) to (p.leftleg) to[out=90,in=-160] (h) {};
		\end{pgfonlayer}
  \end{tikzpicture}
\end{xlrbox}

\begin{xlrbox}{comb3}
  \begin{tikzpicture}
    \node[pants,top] (p) {};
    \node[tube,blue,yscale=1.3,anchor=top] (P) at (p.rightleg) {};
    \node[end_dot,blue] at (P.bot) {};
    \node[end_dot,blue] at (p.rightleg) {};
    \node[end_dot] at (p.leftleg) {};
    \node[tube,anchor=top,yscale=1.3] (t) at (p.leftleg) {};
    \node[end_dot] at (t.bot) {};
    \node[copants,bot,anchor=leftleg] (c) at (t.bot) {};
    \begin{pgfonlayer}{nodelayer}
			\node[label] (x) at (P.center) {$x$};
      \node[label] (g) at (c.center) {$g$};
      \node[label] (h) at (p.center) {$h$};
      \node[label] (i1) at ([xshift=0.7mm,yshift=1mm]p.leftleg) {$i$};
      \node[label] (i2) at ([xshift=0.7mm,yshift=-1mm]c.leftleg) {$i$};
		\end{pgfonlayer}
		\begin{pgfonlayer}{strings}
			\draw (x) to (P.top) to[out=90,in=-20] (h) to (p.belt) {};
      \draw (x) to (P.bot) to[out=-90,in=20] (g) to (c.belt) {};
      \draw (g) to[out=160,in=-40] (i2) {};
      \draw (h) to[out=-160,in=40] (i1) {};
		\end{pgfonlayer}
  \end{tikzpicture}
\end{xlrbox}

\begin{xlrbox}{comb4}
  \begin{tikzpicture}
    \node[pants,top] (p) {};
    \node[tube,blue,yscale=1.75,anchor=top] (P) at (p.rightleg) {};
    \node[end_dot,blue] at (P.bot) {};
    \node[end_dot,blue] at (p.rightleg) {};
    \node[end_dot] at (p.leftleg) {};
    \node[tube,anchor=top,yscale=1.75] (t) at (p.leftleg) {};
    \node[end_dot,blue] at (t.bot) {};
    \node[copants,bot,anchor=leftleg] (c) at (t.bot) {};
    \begin{pgfonlayer}{nodelayer}
			\node[label] (x) at (P.center) {$x$};
      \node[label,scale=0.8] (g) at (c.center) {$g_i$};
      \node[label,scale=0.8] (h) at (p.center) {$h_i$};
		\end{pgfonlayer}
		\begin{pgfonlayer}{strings}
			\draw (x) to (p.rightleg) to[out=90,in=-20] (h) to (p.belt) {};
      \draw (x) to (c.rightleg) to[out=-90,in=20] (g) to (c.belt) {};
		\end{pgfonlayer}
  \end{tikzpicture}
\end{xlrbox}

\begin{xlrbox}{comb5}
  \begin{tikzpicture}
    \node[pants,top] (p) {};
    \node[tube,blue,yscale=1.75,anchor=top] (P) at (p.rightleg) {};
    \node[end_dot,blue] at (P.bot) {};
    \node[end_dot,blue] at (p.rightleg) {};
    \node[end_dot] at (p.leftleg) {};
    \node[tube,anchor=top,yscale=1.75] (t) at (p.leftleg) {};
    \node[end_dot,blue] at (t.bot) {};
    \node[copants,bot,anchor=leftleg] (c) at (t.bot) {};
    \begin{pgfonlayer}{nodelayer}
			\node[label] (x) at (P.center) {$x$};
      \node[label,scale=0.8] (g) at ([yshift=1mm]P.bot) {$g_i$};
      \node[label,scale=0.8] (h) at ([yshift=-1mm]P.top) {$h_i$};
		\end{pgfonlayer}
		\begin{pgfonlayer}{strings}
			\draw (x) to (h) to (P.top) to[out=90,in=-90] (p.belt) {};
      \draw (x) to (g) to (P.bot) to[out=-90,in=90] (c.belt) {};
		\end{pgfonlayer}
  \end{tikzpicture}
\end{xlrbox}

\begin{prop}\label{prop:action_strength}
  Let $P\cong M_{-,\bl}(X)$ be a matrix amplification profunctor and suppose $P$ permits a strength.
  Then the corresponding strength in action form $\xi$ is an isomorphism.
\end{prop}
\begin{proof}
  By the unitality of the strength, $\xi$ has a completely contractive right inverse,
  \begin{equation*}
    \kappa := \quad \xusebox{P} \morph{\rho^{-1}} \xusebox{P2} \morph{\epsilon_I} \xusebox{P3}
  \end{equation*}
  which acts to send $x\in P(a,b)$ to $[1_a,x,1_b]_1$, the equivalence class under the coend equivalence relation containing the triple $1_a\in\B(a,a)$, $x\in P(a,b)$ and $1_a\in\B(a,a)$ where the residual is $1$.

  Now consider an elementary element $[g,x,f]$ of the coend (one not given by a sum over such elements), and take a resolution of the identity to see,
  \begin{equation*}
    \xusebox{comb1} = \sum_{i=1}^n \xusebox{comb2} = \sum_{i=1}^n \xusebox{comb3} = \sum_{i=1}^n \xusebox{comb4} = \sum_{i=1}^n \xusebox{comb5},
  \end{equation*}
  so that every element can be written as $\sum_{i=1}^n [1,h_i\triangleright x \triangleleft g_i,1]_1 = \kappa \left(\sum_{i=1}^n h_i\triangleright x \triangleleft g_i \right)$, and thus lies in the image of $\kappa$.
  These elementary elements are a dense subspace of the coend so that the image of $\kappa$ is dense.
  So $\kappa$ is a dense linear contraction with a contractive left inverse $\xi$ and thus is an isometric isomorphism.
\end{proof}

\begin{prop}
  Every operator space permits a strength.
\end{prop}
\begin{proof}
  Taking $x=y$ in axiom \hyperref[ax:Linfty]{($L^\infty$)} immediately gives $\norm{x^{\oplus n}} = \norm{x}$.
\end{proof}

\begin{example}
  $\pcomplex{\infty}$ permits a strength since it is straightforward to see $\norm{x^{\oplus n}}_\mathrm{op} = \norm{x}_\mathrm{op}$ for any complex matrix $x\in M_{kl}(\complex)$.
  Alternatively, we use Proposition \ref{prop:identity} to see that $\pcomplex{\infty}$ is the identity profunctor and note it has a strength given by $\epsilon_\otimes$ coming from the adjoint pseudomonoid structure.
\end{example}

\begin{example}
  $\pcomplex{p}$ does not permit a strength for $p<\infty$.
  Just consider $1\in\complex$ and note $\norm{1_n\otimes 1} = n^{1/p} > \norm{1} = 1$.
  In particular, the unit $\pcomplex{1}$ of Day convolution on $\Prof(\mat)$ does not permit a strength.
\end{example}

Strong profunctors and strong natural transformations assemble into a category $\StProf_\cosmos(\C)$ which satisfies the following universal property.

\begin{thm}[\cite{garner}]
  $\StProf_\cosmos(\C)$ is the universal normalisation of the duoidal category $\Prof_\cosmos(\C)$.
\end{thm}

The upshot of this result is that the category $\BanStProf(\mat)$ of strong matrix amplification profunctors is normal duoidal.
It inherits the two tensor products from $\BanProf(\mat)$ together with their duoidal interchange but the unit of both is now $\pcomplex{\infty}$.
The sequencing tensor remains effectively unchanged, we just equip $P\seq Q$ with its canonical strength coming from those of $P$ and $Q$.
As for the Day convolution, we coequalise the strengths on $P$ and on $Q$,
\begin{equation*}
  \begin{tikzcd}
    (P\star 1)\star Q \ar[r,shift left=0.8ex,"\xi_P\star 1"] \ar[r,shift right=0.8ex,"(1\star\xi_Q)\alpha"'] & P\star Q \ar[r] & P\star_\sim Q
  \end{tikzcd}.
\end{equation*}

\begin{prop}
  For strong matrix amplification profunctors, $P\star_{\sim} Q \cong P\star Q$.
\end{prop}
\begin{proof}
  By Proposition \ref{prop:action_strength} the unique action-form strength $\xi$ for a matrix amplification profunctor (when it exists) is an isomorphism with inverse $\kappa$.
  It is straightforward to check that,
  \begin{equation*}
    (\xi_P\star 1) (\kappa\star 1) = 1_{P\star Q} = (1\star \xi_Q)\alpha (\kappa\star 1),
  \end{equation*}
  using naturality and the triangle and hexagon coherence conditions for the symmetric pseudomonoid.
  Thus $\kappa\star 1$ acts as a common right inverse to the two arrows we are coequalising, but since $\kappa$ is an isomorphism, we have
  \begin{equation*}
    (\xi_P\star 1) = (1\star \xi_Q)\alpha,
  \end{equation*}
  and the two arrows actually agree.
  Thus we may take $P\star Q$ as the coequaliser.
\end{proof}

Thus by passing to $\BanStProf(\mat)$ we do not change the tensor products, we merely pick out the matrix amplification profunctors that permit a (canonical) strength.
Such profunctors then permit $\pcomplex{\infty}$ as the unit of $\star$.

For every endoprofunctor $P:\C\pmorph\C$ there is a free strong endoprofunctor $FP:\C\pmorph\C$ given by
\begin{equation*}
  FP = \int^{xyz} \C(-,x\otimes y) \otimes P(y,z) \otimes \C(x\otimes z,\bl),
\end{equation*}
giving rise to an adjunction \cite{pastro_street}.
\begin{equation}\label{eq:free_strongprof}
  \begin{tikzcd}
    \StProf_\cosmos(\C) \ar[r, "U", shift left=1ex, ""{name=top},hookrightarrow]
    & \Prof_\cosmos(\C) \ar[l, "F", shift left=1ex, ""{name=bot}] \ar[phantom, "\scriptstyle\top" , from=top, to=bot]
  \end{tikzcd}
\end{equation}
We note that $U$ is $\otimes$-lax $\seq$-strong and $F$ is $\otimes$-strong $\seq$-oplax.

We now note that strong profunctors are also a copresheaf category.
\begin{thm}[\cite{pastro_street}]
  $\StProf_\cosmos(\C) \simeq \copsh{D(\C)}$
\end{thm}
Here $D(\C)$ is the \textit{double} of a monoidal category, also known in applications to bidirectional data accessors as the category of coend optics \cite{clarke_profunctor}.

\begin{defn}
  The \textbf{double} $D(\C)$ of a monoidal category $\C$ has objects given by pairs $(a,a')$ of objects $a$ and $a'$ of $\C$ and hom-objects given by,
  \begin{equation*}
    D(\C)((a,a'),(b,b')) = \int^x \C(b,x\otimes a) \otimes \C(x\otimes a',b').
  \end{equation*}
\end{defn}

The presentable copresheaves of $D(\mat)$ are quite interesting, we shall now classify them.
The simplest way of doing so is to make use of the following result from operator space theory.

\begin{prop}[\cite{blecher}]\label{prop:haagerup_row_column}
  $\complex^m_r \htimes \complex^n_c \cong S^1(\complex^n,\complex^m)$.
\end{prop}

\begin{xlrbox}{trace_space}
  \begin{tikzpicture}
    \node[mult] (m) {};
    \node[iden, anchor=top,yscale=0.85] (i) at (m.leftleg) {};
    \node[comult,anchor=leftleg] (c) at (i.bot) {};
    \node[representable,anchor=north] at (m.rightleg) {$n$};
    \node[representable,anchor=south] at (c.rightleg) {$m$};
  \end{tikzpicture}
\end{xlrbox}

\begin{prop}\label{prop:trace_spaces}
  We have
  \begin{equation*}
    y_{(m,n)} = \ \xusebox{trace_space} \ \cong \ S^1(\complex^n,\complex^m).
  \end{equation*}
\end{prop}
\begin{proof}
  This is immediate by Proposition \ref{prop:haagerup_row_column} together with the characterisation of the row and column spaces in Propositions \ref{prop:column_space} and \ref{prop:row_space} and the coend as the Haagerup tensor in Proposition \ref{thm:sequencing_haagerup}.
\end{proof}

\begin{remark}
  The purist may wish for a direct proof of $\complex^m_r \seq \complex^n_c \cong S^1(\complex^n,\complex^m)$ from our profunctorial point of view, rather than importing that result from operator space theory.
  Indeed one could pursue such a result by unpacking the norms on the coend expression for $y_{(m,n)}$, though we feel this would be noticable more effort only to ultimately duplicate pre-existing work in the operator space literature.
  Thus we satisfy ourselves with the much more concise proof available by importing this result.
  It should be stressed that the real value of the previous proposition is the characterisation of the representable copresheaves and the vital role they will play.
\end{remark}

\begin{xlrbox}{bounded_space}
  \begin{tikzpicture}
    \node[comult,anchor=leftleg] (c) {};
    \node[mult,anchor=top] (m) at (c.bot) {};
    \node[iden, anchor=bot,yscale=0.5] (i) at (c.leftleg) {};
    \node[iden, anchor=top,yscale=0.5] (i) at (m.leftleg) {};
    \node[representable,anchor=north] at (m.rightleg) {$m$};
    \node[representable,anchor=south] at (c.rightleg) {$n$};
  \end{tikzpicture}
\end{xlrbox}

\begin{xlrbox}{bounded_space_underlying1}
  \begin{tikzpicture}
    \node[comult,anchor=leftleg] (c) {};
    \node[mult,anchor=top] (m) at (c.bot) {};
    \node[representable,anchor=north] at (m.rightleg) {$m$};
    \node[representable,anchor=south] at (c.rightleg) {$n$};
    \node[unit,anchor=top] at (m.leftleg) {};
    \node[counit,anchor=bot] at (c.leftleg) {};
  \end{tikzpicture}
\end{xlrbox}

\begin{xlrbox}{bounded_space_underlying2}
  \begin{tikzpicture}
    \node[iden] (i) {};
    \node[representable,anchor=north] at (i.bot) {$m$};
    \node[representable,anchor=south] at (i.top) {$n$};
  \end{tikzpicture}
\end{xlrbox}

\begin{prop}
  We have
  \begin{equation*}
    \xusebox{bounded_space} \ \cong \ \B(\complex^m,\complex^n),
  \end{equation*}
  and thus $\complex^m_c \seq \complex^n_r \cong \B(\complex^m,\complex^n)$.
\end{prop}
\begin{proof}
  The left hand side is the matrix amplification profunctor,
  \begin{equation*}
    \int^k \mat(-\times m,k) \projtimes \mat(k,-\times n) \cong \mat(-\times m,-\times n)
  \end{equation*}
  by the Yoneda lemma, which because it is $\ban$-enriched must be a isometric isomorphism.
  Thus we can consider the latter matrix amplification profunctor which we know, by definition, is equipped with the operator norm on each matrix space.
  Finally note the underlying space is,
  \begin{equation*}
    \xusebox{bounded_space_underlying1} \ \cong \ \xusebox{bounded_space_underlying2} \ = \ \B(\complex^m,\complex^n),
  \end{equation*}
  as expected.
\end{proof}

In finite dimensions, the duality between trace class and bounded operators is now immediate by the Yoneda lemma.

\begin{prop}
  \begin{equation*}
    S^1(\complex^n,\complex^m)^* \cong \left( \xusebox{trace_space} \right)^* \cong \xusebox{bounded_space} \cong \B(\complex^m,\complex^n).
  \end{equation*}
\end{prop}
\begin{proof}
  We use the usual expression for the internal hom of Day convolution, then apply the Yoneda lemma.
  \begin{align*} 
    S^1(\complex^n,\complex^m)^*(-,\bl) \cong y_{(m,n)}^*(-,\bl) = [y_{(m,n)},\pcomplex{\infty}](-,\bl) \\ = \int_{(k,l)} \ban\big(y_{(m,n)}(k,l), \mat(k\times-,l\times\bl)\big) \cong \mat(m\times-,n\times\bl) \cong \B(\complex^m,\complex^n)
  \end{align*}
\end{proof}

Similarly, we can establish the duality between finite dimensional row and column spaces by a special case of the previous Proposition, and thus by Yoneda.

\begin{cor}
  \begin{equation*}
    (\complex^n_c)^* \cong \left( \xusebox{column_space} \right)^* \cong \xusebox{row_space} \cong \complex^n_r, \quad \mathrm{and} \quad (\complex^n_r)^* \cong \left( \xusebox{row_space} \right)^* \cong \xusebox{column_space} \cong \complex^n_c.
  \end{equation*}
\end{cor}
\begin{proof}
  Immediate by considering $y_{(1,n)}$ and $y_{(n,1)}$.
\end{proof}

\section{Localisation to Operator Spaces by the \hyperref[ax:Linfty]{($L^\infty$)} Axiom}

Thus far we have shown that matricially normed spaces are a presheaf category $[\opcat{\mat}\projtimes\mat,\ban]$ and the strong matricially normed spaces are a reflective subcategory which is also a presheaf category $[D(\mat),\ban]$.
We now proceed to further localise this presheaf category to single out the operator spaces.

It is perhaps worth commenting on why we do this inside strong matricially normed spaces and not all matricially normed spaces.
The most obvious reason is that we can recover operator spaces as a localisation of all matricially normed spaces by simply composing with the adjunction \eqref{eq:free_strongprof}.
The second reason is that the localisation of strong matricially normed spaces is more well-behaved with respect to the projective tensor product since the unit $1\cong\pcomplex{\infty}$ agrees with that of operator spaces while that of all matricially normed spaces $\pcomplex{1}$ does not.
This allows us to localise to operator spaces and have the duoidal structure descend in the desired fashion.
The third and perhaps most important reason, is that the corepresentables in $[\opcat{\mat}\projtimes\mat,\ban]$ are not operator spaces while those of $[D(\mat),\ban]$ are---namely the finite dimensional trace class operator spaces (Proposition \ref{prop:trace_spaces}).
Since the corepresentables are dense in the copresheaf category, they are very useful to understand and are preserved by the localisation from strong matricially normed spaces.

\subsection{Operator Spaces as a Localisation}

For the rest of this article we will make much use of enriched factorisation systems, for which we refer the reader to \cite{day_factorisation,lucyshyn-wright-factorisation,lucyshyn-wright}, though  most of the following arguments can be understood by readers familiar with ordinary factorisation systems.

Recall that a factorisation system $(\E,\M)$ on $\C$ is $\textit{proper}$ when every morphism in $\E$ is an epimorphism and every morphism in $\M$ is a monomorphism.
An analogous definition holds for $\cosmos$-factorisation systems replacing epimorphisms with $\cosmos$-epimorphisms and monomorphisms with $\cosmos$-monomorphisms \cite{lucyshyn-wright}.

$\ban_0$ has a proper factorisation system $(\mathcal{E},\mathcal{M})$ where $\mathcal{E}$ is the class of epimorphisms (the dense maps) and $\mathcal{M}$ is the class of extremal monomorphisms (the isometries or equivalently, the inclusions of closed subspaces with the induced norm) \cite{kelly,adamek_rosicky}.
This can be promoted to a $\ban$-factorisation system on $\ban$ since if $m:Y\hookrightarrow Z$ is in $\M$, then $\B(1,m):\B(X,Y)\morph{}\B(X,Z)$ preserves the operator norm $\norm{mf} = \norm{f}$ and is therefore also an isometry and in $\M$.
Thus the class $\M$ is closed under powers and we can use \cite[Theorem 5.7]{lucyshyn-wright-factorisation}.

Furthermore, $\ban$ is \textit{locally bounded} \cite{kelly} which permits us to make use of the following theorem.

\begin{thm}[{\cite[Theorem 6.5]{kelly}}]
  Let $\cosmos$ be a locally bounded category and $\C$ be a small $\cosmos$-category.
  Let $\Theta$ be a set of maps $\theta:M_\theta\morph{}N_\theta$ in $[\C,\cosmos]_0$ where the $N_\theta$ form (to within isomorphism) a small set.
  Let $\mathcal{L}$ be the full subcategory of $[\C,\cosmos]$ on the objects which are $\theta$-local for all $\theta\in\Theta$.
  Then $\mathcal{L}$ is reflective in $[\C,\cosmos]$.
\end{thm}

By \textit{reflective} here we mean that the canonical subcategory inclusion has a left adjoint.
\begin{equation*}
  \begin{tikzcd}
    \mathcal{L} \ar[r, shift left=1ex, ""{name=top},hookrightarrow]
    & {[\C,\cosmos]} \ar[l, shift left=1ex, ""{name=bot}] \ar[phantom, "\scriptstyle\top" , from=top, to=bot]
  \end{tikzcd}
\end{equation*}
An object $C$ of a $\cosmos$-category $\C$ is $\theta$-\textit{local} with respect a map $\theta:M\morph{}N$ of $\C_0$ when the map,
\begin{equation*}
  \C(\theta,1) : \C(N,C) \morph{} \C(M,C),
\end{equation*}
is an isomorphism in $\cosmos_0$.

Let us now show how to construct the \hyperlink{ax:Linfty}{($L^\infty$)} axiom as a locality condition.
Let $m=m_1+m_2$ and $n=n_1+n_2$ for some $m_i,n_i\in\nats$.
Write $\pi_i^m:m\morph{}m_i$ and $\pi_i^n:n\morph{}n_i$ for the projections and $\iota_i^m:m_i\morph{}m$ and $\iota_i^n:n_i\morph{}n$ for the inclusions.
By Yoneda, we can consider their actions on representables,
\begin{equation*}
  y_{\iota_i^m,\pi_i^n} : y_{m_i,n_i} \morph{} y_{m,n},
\end{equation*}
these maps giving the projections (note the reversal of variance due to Yoneda) onto each component of the diagonal.
The unique map out of the coproduct then gives the projection onto the diagonal,
\begin{equation*}
  j := [y_{\iota_1^m,\pi_1^n},y_{\iota_2^m,\pi_2^n}] : y_{m_1,n_1}\oplus_1 y_{m_2,n_2} \morph{} y_{m,n}.
\end{equation*}

Since $\ban$ has a proper $\ban$-factorisation system we can lift this to get a proper $\ban$-factorisation system on the copresheaf category where we take factorisations objectwise.
We can use this to factor $j$.
\begin{equation*}
  \begin{tikzcd}
    y_{m_1,n_1}\oplus_1 y_{m_2,n_2} \ar[rr,"j"] \ar[rd,"s"',twoheadrightarrow] & & y_{m,n} \\
    & \text{im}(j) \ar[ru,hookrightarrow] &
  \end{tikzcd}
\end{equation*}
Now note that,
\begin{align*}
  \BanStProf(\mat)(y_{m_1,n_1}\oplus_1 y_{m_2,n_2},P) & \cong \BanStProf(\mat)(y_{m_1,n_1},P) \oplus_\infty \BanStProf(\mat)(y_{m_2,n_2},P) \\ 
  & \cong P(m_1,n_1) \oplus_\infty P(m_2,n_2),
\end{align*}
using the continuity of the hom-functor and then the Yoneda lemma.
Note the norm on this space is $\max\{\norm{x},\norm{y}\}$ for $x\in P(m_1,n_1)$ and $y\in P(m_2,n_2)$.
The space $\text{im}(j)$, on the other hand, captures the closed subspace of $y_{m,n}$ that vanishes on the off-diagonal together with the inherited norm.
That is, any map $\text{im}(j) \morph{} P$ has a unique extension to a map $y_{m,n} \morph{}P$ vanishing on the off-diagonal.
By Yoneda, we can then conclude that $\text{im}(j) \morph{} P$ is given by an element of $P(m,n)$ vanishing on the off-diagonal.

Thus if $P$ is $s$-local then we have an isometric isomorphism,
\begin{equation*}
  \BanStProf(\mat)(s,1): \BanStProf(\mat)(\text{im}(j),P) \cong \BanStProf(\mat)(y_{m_1,n_1}\oplus_1 y_{m_2,n_2},P),
\end{equation*}
and thus 
\begin{equation*}
  \norm{\begin{pmatrix}
    x & 0 \\
    0 & y
  \end{pmatrix}}_{m+n} = \max\{\norm{x}_m, \norm{y}_n\}.
\end{equation*}
If $P$ is now orthogonal to the analogous $s$ for each $m_1,m_2,n_1,n_2$ then the \hyperref[ax:Linfty]{($L^\infty$)} axiom holds and $P$ is equivalent to an operator space.

\begin{prop}
  A strong matrix amplification profunctor is equivalent to an operator space precisely when, for every $m_1,m_2,n_1,n_2\in\nats$, it is $s$-local with respect to the map $s:y_{m_1,n_1}\oplus_1 y_{m_2,n_2}\morph{}\mathrm{im}(j)$ given by the epimorphism of the $(\mathcal{E},\mathcal{M})$ factorisation of $j:y_{m_1,n_1}\oplus_1 y_{m_2,n_2}\morph{}y_{m,n}$.
\end{prop}
\begin{proof}
  See earlier discussion.
\end{proof}

\begin{prop}
  The category $\os$ of operator spaces is equivalent to the localisation of $\BanStProf(\mat)$ given by the objects $s$-local with respect to all the $s:y_{m_1,n_1}\oplus_1 y_{m_2,n_2}\morph{}\mathrm{im}(j)$.
\end{prop}
\begin{proof}
  Immediate by previous identification.
\end{proof}

Therefore we have the following adjunction.
\begin{equation*}
  \begin{tikzcd}
    \os \ar[r, "i", shift left=1ex, ""{name=top},hookrightarrow]
    & \BanStProf(\mat) \ar[l, "L", shift left=1ex, ""{name=bot}] \ar[phantom, "\scriptstyle\top" , from=top, to=bot]
  \end{tikzcd}
\end{equation*}

\subsection{Local Presentability of Operator Spaces}
It has recently been shown that operator spaces form a locally countably presentable category \cite{lindenhovius}.
In this section we will recover this result from our copresheaf-theoretic perspective, generalise it to the $\ban$-enriched setting and point out that a number of related categories are also locally countably presentable.

First we note that $\ban_0$ is well-known to be a locally countably presentable category \cite{adamek_rosicky,kelly}.
In fact, $\ban$ is locally countably presentable as a symmetric monoidal closed category in the sense of \cite{kelly_structures}: simply note that $\complex$ is a strong generator of the underlying category and thus the unit object is countably presentable and $\complex\projtimes\complex\cong\complex$ so tensors of strong generators are still countably presentable.
This makes it a cosmos for which enriched local countably presentability is particularly well-behaved and we can make use of a number of definitions of results of \cite{kelly_structures} which we now recall.

\begin{defn}[\cite{kelly_structures} §7.4]
  Let $\C$ be a $\cosmos$-category.
  A object $c$ of $\C$ is $\aleph_1$-\textbf{presentable} if $\C(c,-):\C\morph{}\cosmos$ preserves small conical $\aleph_1$-filtered colimits.
  $\C$ is \textbf{locally $\aleph_1$-presentable} when it is cocomplete and has a strong generator of $\aleph_1$-presentable objects.
\end{defn}

\begin{prop}[\cite{adamek_rosicky} Corollary 1.54, \cite{kelly_structures} Example 3.4]\label{prop:functor_cat_loc_pres}
  Let $\C$ be a small category and $\cosmos$ be locally $\aleph_1$-presentable.
  Then $[\C,\cosmos]$ is locally $\aleph_1$-presentable.
\end{prop}

\begin{prop}[\cite{kelly_structures} Proposition 7.5]
  Let $\cosmos$ be locally $\aleph_1$-presentable as a symmetric monoidal closed category.
  If $\C$ is locally $\aleph_1$-presentable then so is $\C_0$.
\end{prop}

It is now immediate that matricially normed spaces and strong matricially normed spaces are also locally countably presentable.

\begin{cor}
  $\mns\simeq [\opcat{\mat}\projtimes\mat,\ban]$, $\BanStProf(\mat) \simeq [D(\mat),\ban]$ and their underlying categories are locally countably presentable.
\end{cor}

\begin{prop}
  The finite dimensional trace class operator spaces $S^1(\complex^m,\complex^n)$ form a strong generator of the category of strong matrix amplification profunctors.
\end{prop}
\begin{proof}
  This is immediate by the fact that representable copresheaves always strongly generate the category and $y_{m,n}\cong S^1(\complex^n,\complex^m)$ by Proposition \ref{prop:trace_spaces}.
\end{proof}

\begin{prop}
  The finite dimensional trace class operator spaces $S^1(\complex^m,\complex^n)$ form a strong generator of $\os$.
\end{prop}
\begin{proof}
  Since the corepresentables $y_{m,n}$ strongly generate $\BanStProf(\mat)$, their localisations $Ly_{m,n}$ strongly generate $\os$ as is standard in this sort of localisation situation: to see this is a short calculation involving the reflector and the full-faithfulness of $i$.
  Furthermore, since the corepresentables are already operator spaces, they are preserved under localisation $Ly_{m,n}\cong y_{m,n}$.
\end{proof}

\begin{prop}
  $\os$ and thus $\os_0$ are locally countably presentable.
\end{prop}
\begin{proof}
  Since $\BanStProf(\mat)$ is cocomplete, we can compute weighted colimits in $\os$ using the reflector.
  Let $W:\opcat{J}\morph{}\ban$ be a weight and $D:J\morph{}\os$ be a diagram, then we see
  \begin{align*}
    \os(L(W\ast iD), P) & \cong \BanStProf(\mat)(W\ast iD,iP) \cong [\opcat{J},\ban](W,\BanStProf(\mat)(iD-,iP)) \\ 
    & \cong [\opcat{J},\ban](W,\os(D-,P)) \cong \os(W\ast D,P),
  \end{align*}
  so that $L(W\ast iD) \cong W\ast D$.
  Thus $\os$ is cocomplete.

  Now we show that the localisations $Ly_{m,n}$ of the corepresentables are $\aleph_1$-presentable.
  Take a $\aleph_1$-filtered diagram $D:J\morph{}\os$ and write $Z:=\colim_j iD_j$, that is we take the colimit in $\StProf(\mat)$, i.e.\ pointwise.
  Since each $D_j$ is an operator space, the \hyperref[ax:Linfty]{($L^\infty$)} axiom means there is a contraction,
  \begin{equation*}
    D_j(m_1,n_1) \oplus_\infty D_j(m_2,n_2) \morph{} D_j(m_1+m_2,n_1+n_2),
  \end{equation*}
  for each $j,m_i,n_i$.
  Take the colimit of these contractions and then note that because $\ban_0$ is locally $\aleph_1$-presentable, $\aleph_1$-filtered colimits commute with $\aleph_1$-small limits there (\cite{adamek_rosicky} Proposition 1.59), so
  \begin{equation*}
    \colim_j (D_j(m_1,n_1)\oplus_\infty D_j(m_2,n_2)) \cong \colim_j D_j(m_1,n_1) \oplus_\infty \colim_j D_j(m_2,n_2).
  \end{equation*}
  This gives us a contraction,
  \begin{equation*}
    Z(m_1,n_1) \oplus_\infty Z(m_2,n_2) \morph{} Z(m_1+m_2,n_1+n_2),
  \end{equation*}
  so that $\norm{x+y} \leq \max\{\norm{x},\norm{y}\}$ for $x\in Z(m_1,n_1)$ and $y\in Z(m_2,n_2)$.
  By considering the diagonal block extraction maps,
  \begin{equation*}
    \begin{pmatrix}
      x & 0 \\
      0 & y
    \end{pmatrix}
    \mapsto
    \begin{pmatrix}
      1 & 0
    \end{pmatrix}
    \begin{pmatrix}
      x & 0 \\
      0 & y
    \end{pmatrix}
    \begin{pmatrix}
      1 \\
      0
    \end{pmatrix}
    =
    \begin{pmatrix}
      x 
    \end{pmatrix}
  \end{equation*}
  and similar for $y$, axiom \hyperref[ax:C]{(C)} implies these are contractive and gives the other bound, $\max\{\norm{x},\norm{y}\} \leq \norm{x+y}$.
  Thus $Z$ is still an operator space, and in particular, conical $\aleph_1$-filtered colimits of operator spaces can be calculated pointwise in $\BanStProf(\mat)$.

  Write $Z = \colim_j iD_j =: iX$ for some operator space $X$.
  The full-faithfulness of $i$ implies that $X \cong \colim_j D_j$.
  To see this we calculate,
  \begin{align*}
    \os(X,P) & \cong \BanStProf(\mat)(iX,iP) = \BanStProf(\mat)(\colim_j iD_j,iP) \\
    & \cong \lim_j \BanStProf(\mat)(iD_j,iP) \cong \lim_j \os(D_j,P) \cong \os(\colim_j D_j,P).
  \end{align*}

  Finally we show that the $Ly_{m,n}$ are $\aleph_1$-presentable
  \begin{align*}
    \os(Ly_{m,n},\colim_j D_j) & \cong \BanStProf(\mat)(y_{m,n},i \, \colim_j D_j) \cong \BanStProf(\mat)(y_{m,n},\colim_j iD_j) \\
    & \cong \colim_j \BanStProf(\mat)(y_{m,n},iD_j) \cong \colim_j \os(Ly_{m,n},D_j),
  \end{align*}
  where we have used, in order: the localisation adjunction; that $i$ preserves conical $\aleph_1$-filtered colimits; that the $y_{m,n}$ are $\aleph_1$-presentable in $\BanStProf(\mat)$; and the localisation adjunction.
\end{proof}

\subsection{Behaviour of the Localisation with the Projective Tensor}
We will now proceed to show that the localisation to operator spaces is a monoidal localisation for Day convolution $\star$.
We will make use of Day's Reflection Theorem.

\begin{thm}[\cite{day_reflection,day_monoidal_localisation}]\label{thm:day}
  Let $i:\C\morph{}\D$ be a reflective embedding with left adjoint $L:\D\morph{}\C$ and let $\D$ be closed monoidal.
  If the internal-hom $[D,iC]$ is local for all local $C\in\C$ and $D\in \D$ then the localisation is a monoidal localisation.
  It is equivalent to check that $[G,iC]$ is local for all local $C\in\C$ and $G$ in a dense generating class of $\D$.
  In this case $\C$ is monoidal closed with tensor $X\barotimes Y = L(iX\otimes iY)$, unit $LI$ and internal-hom $[iX,iY]_\D \cong i[X,Y]_\C$; the functor $i$ is lax monoidal; $L$ is strong monoidal; and the unit and counit of the adjunction are monoidal.
\end{thm}

\begin{prop}
  The localisation to operator spaces is monoidal for Day convolution (the projective tensor).
\end{prop}
\begin{proof}
  The corepresentables $y_{m,n}$ are dense and thus all we need to check is that $[y_{m,n},X]_\star \cong X(m\times-,n\times\bl)$ is local when $X$ is local.
  Since $X$ is an operator space, it is routine to see that the \hyperref[ax:Linfty]{($L^\infty$)} axiom also holds for its amplification $X(m\times-,n\times\bl)$ and thus it is also an operator space and so local.
\end{proof}

So $\os$ has a closed monoidal structure $X\star_\os Y := L(iX\star iY)$ with unit $L1$.
It is now straightforward to see that this tensor must be the projective tensor product of operator spaces, for we have,
\begin{align*}
  \os(X\star_\os Y,Z) = \os(L(iX\star iY),Z) \cong \BanStProf(\mat)(iX\star iY,iZ).
\end{align*}
Note that Day convolution in $\BanStProf(\mat)$ represents the space of jointly contractive maps (see the discussion around Theorem \ref{thm:day_projective}), so this is the universal property of the projective tensor restricted to just the operator spaces.
Using the identification of Proposition \ref{prop:identity}, $1\cong\pcomplex{\infty}$ is an operator space and therefore left invariant by the localisation.
Furthermore, by the known result that the projective tensor of two operator spaces is an operator space \cite{blecher}, $iX\star iY$ is already an operator space and is therefore left invariant by $L$.
So we have that $i$ is $\star$-strong and by Day's reflection theorem that $L$ is also $\star$-strong.

\section{Localisation by Double Duals}
We shall now present another way to achieve the same localisation that is more suited to the general setting of $\StProf_\cosmos(\C)$ and also to transferring the Haagerup tensor and defining the injective tensor product.
Before treating this case, will shall first develop some of our results in a more general setting.
We start by considering how to localise duoidal categories and have the duoidal structure carry over to the localisation.

\subsection{Duoidal Localisation}
Let us fix a closed symmetric monoidal $\cosmos$-category $(\C,\otimes,I)$ with a proper $\cosmos$-factorisation system $(\mathcal{E},\mathcal{M}$).
Let us further fix an object $\bot$ of $\C$.
We will be interested in the continuation monad $X^{**}:= [[X,\bot],\bot]$ on $\C$ and note that this is induced by the adjunction,
\begin{equation*}
  \begin{tikzcd}
    \C \ar[r, "{\opcat{[-,\bot]}}", shift left=1ex, ""{name=top}]
    & \opcat{\C} \ar[l, "{[-,\bot]}", shift left=1ex, ""{name=bot}] \ar[phantom, "\scriptstyle\bot" , from=top, to=bot]
  \end{tikzcd}
\end{equation*}

We will make use of a couple of theorems.
\begin{thm}[\cite{lucyshyn-wright}, Corollary 6.24]\label{thm:lucyshyn-wright_localisation}
  Let $\C$ be a $\cosmos$-category with a proper $\cosmos$-factorisation system $(\mathcal{E},\mathcal{M}$).
  Let $(T,\mu,\eta)$ be a $\cosmos$-monad on $\C$.
  An object $X$ of $\C$ will be called $T$-\textit{separated} when the unit $\eta_X:X\morph{}TX$ is in $\mathcal{M}$.
  Then the full sub-category $\C_\mathrm{sep}$ of $T$-separated objects is reflective in $\C$.
\end{thm}

\begin{thm}[\cite{lucyshyn-wright}, Proposition 6.13]\label{thm:lucyshyn-wright_separated}
  Let $\C$ be a $\cosmos$-category with a proper $\cosmos$-factorisation system $(\mathcal{E},\mathcal{M}$).
  Let $(T,\mu,\eta)$ be a $\cosmos$-monad on $\C$ induced by an adjunction $(F:\C\morph{}\D) \dashv (G:\D\morph{}\C)$.
  Then an object $C$ in $\C$ is $T$-separated if and only if there exists a map $m:C\hookrightarrow GD$ in $\mathcal{M}$ for some object $D$ of $\D$.
\end{thm}

In our setting, an object $X$ of $\C$ is separated when the canonical map $X\morph{}X^{**}$ is in $\mathcal{M}$.
By Theorem \ref{thm:lucyshyn-wright_separated} this is equivalent to there being a map $X\hookrightarrow Y^*$ in $\mathcal{M}$ for some $Y$, so the separated objects are precisely those that permit an $\mathcal{M}$-embedding into a dual object.
By Theorem \ref{thm:lucyshyn-wright_localisation} we now have a reflective localisation,
\begin{equation*}
  \begin{tikzcd}
    \C_\text{sep} \ar[r, "i", shift left=1ex, ""{name=top},hookrightarrow]
    & \C \ar[l, "L", shift left=1ex, ""{name=bot}] \ar[phantom, "\scriptstyle\top" , from=top, to=bot]
  \end{tikzcd}
\end{equation*}

The following is a short corollary to Day's Reflection Theorem \ref{thm:day}.

\begin{cor}\label{cor:monoidal_localisation}
  Suppose that $[X,-]$ preserves $\mathcal{M}$ for every $X$ in $\C$.
  Then the localisation to $\C_\mathrm{sep}$ is a monoidal localisation.
\end{cor}
\begin{proof}
  If $Y$ is separated, $\eta_Y:Y\morph{}Y^{**}$ is in $\M$ and so $[X,\eta_Y]:[X,Y]\morph{} [X,Y^{**}]$ is in $\M$.
  But $[X,Y^{**}] \cong [X\otimes Y^*,\bot] \cong (X\otimes Y^*)^*$ so that $[X,Y]$ has an $\M$-embedding into a dual object.
  Therefore, $[X,Y]$ is separated by Theorem \ref{thm:lucyshyn-wright_separated}.
  By Day's Reflection Theorem the result follows.
\end{proof}

Let us now assume further structure on $\C$, namely that it is duoidal with $\otimes$ still closed symmetric, and that $\bot$ is a $\seq$-monoid with multiplication $m:\bot\seq\bot\morph{}\bot$ and unit $u:I_{\seq}\morph{}\bot$.
This allows us to construct maps,
\begin{equation*}
  \gamma_{X,Y}:X\seq Y \morph{} (X^* \seq Y^*)^*,
\end{equation*}
given by the transposes to,
\begin{equation*}
  (X\seq Y) \otimes (X^*\seq Y^*) \morph{\delta} (X\otimes X^*) \seq (Y\otimes Y^*) \morph{\mathrm{ev}\seq\mathrm{ev}} \bot \seq \bot \morph{m} \bot.
\end{equation*}
In the case that $\gamma_{X,Y}$ is in $\M$ then $X\seq Y$ has an $\M$-embedding into a dual object and is therefore separated.
So if we assume that for all separated $X$ and $Y$, $\gamma_{X,Y}$ is an $\M$-embedding then the sequencing tensor preserves separated objects.
This allows $\C_\mathrm{sep}$ to inherit the $\seq$ tensor which furthermore continues to distribute duoidally with the $\otimes$ tensor.

\begin{prop}
  Let $\C$ be a $\otimes$-symmetric $\otimes$-closed duoidal $\cosmos$-category with a proper $\cosmos$-factorisation system $(\mathcal{E},\mathcal{M}$).
  Let $\bot$ be a $\seq$-monoid in $\C$ with multiplication $m:\bot\seq\bot\morph{}\bot$ and unit $u:I_{\seq}\morph{}\bot$, the latter of which is in $\M$.
  Suppose that,
  \begin{enumerate}
    \item $[X,-]$ preserves $\mathcal{M}$ for every $X$ in $\C$, and,
    \item for all separated $X$ and $Y$, $\gamma_{X,Y}$ is an $\M$-embedding.
  \end{enumerate}
  Then the category $\C_\mathrm{sep}$ of separated objects for the monad $[[-,\bot],\bot]$ is a reflective duoidal subcategory of $\C$.
\end{prop}
\begin{proof}
  By Corollary \ref{cor:monoidal_localisation} the localisation to $\C_\mathrm{sep}$ is monoidal for $\otimes$, with tensor product $X\barotimes Y = L(iX\otimes iY)$.
  By the discussion just prior to this proposition, when $X$ and $Y$ are separated $X\seq Y$ is separated so we can define $X\barseq Y = L(iX \seq iY) \cong iX \seq iY$.
  The unit $I_\seq$ is separated because $u:I_\seq \hookrightarrow \bot \cong [I_\otimes,\bot]=I_\otimes^*$ witnesses an $\M$-embedding of it into a dual object.
  $\C_\mathrm{sep}$ is a full subcategory of $\C$ so it contains the necessary associativity and unitality isomorphisms for $\seq$ which are clearly still natural and coherent.

  The duoidal distributor is given by the unique map $\overline{\delta}$,
  \begin{equation*}
    \begin{tikzcd}
      (iW \seq iX) \otimes (iY \seq iZ) \ar[r,"\delta"] \ar[d,"\eta^L"'] & (iW \otimes iY) \seq (iX \otimes iZ) \ar[d,"\eta^L\seq\eta^L"] \\
      iL( (iW \seq iX) \otimes (iY \seq iZ) ) \ar[d,equal] & iL(iW \otimes iY) \seq iL(iX \otimes iZ) \ar[d,equal] \\
      i((W \barseq X) \barotimes (Y \barseq Z)) \ar[r,"i\overline{\delta}"',dashed] & i((W \barotimes Y) \barseq (X \barotimes Z))
    \end{tikzcd}
  \end{equation*}
  where $\eta^L$ is the unit of the adjunction $L\dashv i$.
\end{proof}

\subsection{Linearly Distributive Localisation}
We continue to assume in this section that $(\C,\otimes,I)$ is a closed symmetric monoidal $\cosmos$-category with a proper $\cosmos$-factorisation system $(\mathcal{E},\mathcal{M}$).
We take the chosen object $\bot$ to be the unit $I$ so we are looking at the continuation monad $[[-,I],I]$.

Consider the canonical maps,
\begin{equation*}
  \theta_{X,Y}:X\otimes Y \morph{} (X^*\otimes Y^*)^*,
\end{equation*}
given by the transposes of,
\begin{equation*}
  (X\otimes Y)\otimes (X^*\otimes Y^*) \cong (X\otimes X^*)\otimes (Y\otimes Y^*) \morph{\mathrm{ev}\otimes \mathrm{ev}} I\otimes I \cong I.
\end{equation*}
Suppose we factor this map,
\begin{equation*}
  X\otimes Y \twoheadrightarrow X\parr Y \hookrightarrow (X^*\otimes Y^*)^*,
\end{equation*}
defining $X\parr Y$ to be object given (up to isomorphism) by the middle of this factorisation.
In fact, there is another way to define $X\parr Y$ way since,
\begin{equation*}
  (X^*\otimes Y^*)^* = [X^*\otimes Y^*,I] \cong [X^*,Y^{**}],
\end{equation*}
and the following diagram commutes,
\begin{equation*}
  \begin{tikzcd}
    X \otimes Y \ar[r,"\omega_{X,Y}"] \ar[rd,"\theta_{X,Y}"'] & {[Y^*,X]} \ar[d,"{[Y^*,\eta_X]}"]\\
    & {[Y^*,X^{**}]}
  \end{tikzcd}
\end{equation*}
where $\omega_{X,Y}$ is the transpose of $1\otimes\text{ev}:X\otimes Y\otimes Y^* \morph{} X$.
Under the assumption that $[X,-]$ preserves $\M$ for all $X$, we have $[Y^*,\eta_X]$ is in $\M$ for all separated $X$.
Therefore we can instead define $X\parr Y$ to be the factorisation of $\omega_{X,Y}$.

\begin{prop}
  Let $\C$ be a symmetric monoidal $\cosmos$-category with a proper $\cosmos$-factorisation system $(\mathcal{E},\mathcal{M}$).
  Suppose that $[X,-]$ preserves $\mathcal{M}$ for every $X$ in $\C$.
  Then the category $\C_\mathrm{sep}$ of separated objects for the monad $[[-,I],I]$ permits another symmetric tensor product $X\parr Y$ given by the factorisation of either $\theta_{X,Y}$ or $\omega_{X,Y}$.
\end{prop}
\begin{proof}
  Define $\parr$ on morphisms using the factorisation system, namely, take $f\parr g$ to be the unique morphism filling the following diagram.
  \begin{equation}\label{eq:par}
    \begin{tikzcd}
      X\otimes Y \ar[r,"e_{X,Y}",twoheadrightarrow] \ar[d,"f\otimes g"'] & X\parr Y \ar[r,hookrightarrow] \ar[d,"f\parr g",dashed] & (X^*\otimes Y^*)^* \ar[d,"(f^*\otimes g^*)^*"] \\
      X'\otimes Y' \ar[r,"e_{X',Y'}",twoheadrightarrow] & X'\parr Y' \ar[r,hookrightarrow] & ({X'}^*\otimes {Y'}^*)^*
    \end{tikzcd}
  \end{equation}
  Uniqueness makes this assignment functorial and the $e_{X,Y}$ assemble into a natural transformation $X\otimes Y\morph{} X\parr Y$.
  Note that the naturality of $e$ makes the two arrows $(X\otimes Y)\otimes Z \morph{} (X\parr Y)\parr Z$ equal, and similarly for higher arity.

  The unit of $\parr$ is $I$ since $I^*\cong I$ and when $X$ is separated the following map is in $\M$,
  \begin{equation*}
    \begin{tikzcd}
      X\otimes I \ar[r,"\cong"] & X \ar[r,"\eta_X",hookrightarrow] & X^{**} \ar[r,"\cong"] & (X^*\otimes I^*)^*
    \end{tikzcd}.
  \end{equation*}
  Associativity follows by considering the obvious map $(X\otimes Y)\otimes Z \morph{} (X^*\otimes (Y^*\otimes Z^*))^*$, and constructing two factorisations namely,
  \begin{equation*}
    \begin{tikzcd}
      (X\otimes Y)\otimes Z \ar[r,twoheadrightarrow] \ar[d,"\alpha"'] & (X\parr Y)\otimes Z \ar[r,twoheadrightarrow] & (X\parr Y)\parr Z \ar[r,hookrightarrow] \ar[d,"\alpha^{\parr}",dashed] & {[Z^*,X\parr Y]} \ar[r,hookrightarrow] & {[Z^*,(X^*\otimes Y^*)^*]} \ar[d,"(\alpha^{-1})^*"]\\
      X\otimes (Y\otimes Z) \ar[r,twoheadrightarrow] & X\otimes (Y\parr Z) \ar[r,twoheadrightarrow] & X\parr (Y\parr Z) \ar[r,hookrightarrow] & {[X^*,Y\parr Z]} \ar[r,hookrightarrow] & {[X^*,(Y^*\otimes Z^*)^*]}
    \end{tikzcd}
  \end{equation*}
  where the first two arrows on the top and bottom come from the $\E$ part of the factorisation for the $\parr$; the third arrows come from the $\M$ part of the factorisation of $\omega$; and the final arrows come from the $\M$ part of the factorisation of $\theta$.
  We require here the assumption that $[X,-]$ preserves $\M$ to ensure that the final arrows are still in $\M$.
  This assumption also implies that $\E$ is closed under tensors so that the first arrows are still in $\E$.
  Since the outer diagram commutes (uncurry it and use the coherence theorem for symmetric monoidal categories) and provides two factorisations of the same morphism, there must exist the unique arrow $\alpha^\parr$.
  The naturality of $\alpha^\parr$ follows from the naturality of $\alpha$, the naturality of $e$ and the uniqueness of the arrows filling the factorisatons.

  Symmetry is easier and comes from the commutativity of the following diagram,
  \begin{equation*}
    \begin{tikzcd}
      X \otimes Y \ar[d,"\sigma"'] \ar[r,twoheadrightarrow] & X \parr Y \ar[r,hookrightarrow] \ar[d,"\sigma^\parr",dashed] & (X^*\otimes Y^*)^* \ar[d,"(\sigma^{-1})^*"] \\
      Y \otimes X \ar[r,twoheadrightarrow] & Y \parr X \ar[r,hookrightarrow] & (Y^*\otimes X^*)^*
    \end{tikzcd}
  \end{equation*}
  again, one can uncurry it and use the coherence theorem to see that it must commute.

  Coherence also follows from the properties of the proper factorisation system.
  For instance, consider one path of the pentagon coherence for the associator and note that the following diagram commutes,
  \begin{equation}\label{eq:ass1}
    \begin{tikzcd}[nodes in empty cells=true]
      ((W\otimes X)\otimes Y)\otimes Z \ar[r,twoheadrightarrow] \ar[d,twoheadrightarrow,"\alpha\otimes 1"'] & ((W\parr X)\parr Y)\otimes Z \ar[r,twoheadrightarrow] \ar[d,"\alpha^\parr\otimes 1"] & ((W\parr X)\parr Y)\parr Z \ar[d,"\alpha^\parr\parr 1"] \\
      (W\otimes(X\otimes Y))\otimes Z \ar[r,twoheadrightarrow] \ar[ddd,twoheadrightarrow,"\alpha"'] \ar[rd,twoheadrightarrow] & (W\parr(X\parr Y))\otimes Z \ar[r,twoheadrightarrow] & (W\parr(X\parr Y))\parr Z \ar[ddd,"\alpha^\parr"] \\
      & (W\otimes (X\parr Y))\otimes Z \ar[ru,twoheadrightarrow] \ar[d,"\alpha"] & \\
      & W\otimes ((X\parr Y)\otimes Z) \ar[rd,twoheadrightarrow] & \\
      W\otimes((X\otimes Y)\otimes Z) \ar[r,twoheadrightarrow] \ar[d,twoheadrightarrow,"1\otimes \alpha"'] \ar[ru,twoheadrightarrow] & W\otimes((X\parr Y)\parr Z) \ar[r,twoheadrightarrow] \ar[d,"1\otimes\alpha^\parr"] & W\parr((X\parr Y)\parr Z) \ar[d,"1\parr\alpha^\parr"] \\
      W \otimes (X\otimes (Y\otimes Z)) \ar[r,twoheadrightarrow] & W \otimes (X\parr (Y\parr Z)) \ar[r,twoheadrightarrow] & W \parr (X\parr (Y\parr Z))
      \ar[from=1-1,to=2-2,"(\text{a})",phantom]
      \ar[from=5-1,to=6-2,"(\text{a})",phantom]
      \ar[from=1-2,to=2-3,"(\text{b})",phantom]
      \ar[from=5-2,to=6-3,"(\text{b})",phantom]
      \ar[from=2-2,to=3-2,"(\text{e})",phantom]
      \ar[from=4-2,to=5-2,"(\text{e})",phantom]
      \ar[from=3-1,to=4-2,"(\text{c})",phantom]
      \ar[from=3-3,to=4-2,"(\text{d})",phantom]
    \end{tikzcd}
  \end{equation}
  The squares labelled (a) and (d) commute from the definition of $\alpha^\parr$; the squares labelled (b) and (e) from the naturality of $e$; and (c) from the naturality of $\alpha$.
  Again we use the fact that $\E$ is closed under tensoring to see that the top and bottom arrows of the squares labelled (a) are in $\E$.
  Considering the other path around the pentagon coherence gives the following commutative diagram,
  \begin{equation}\label{eq:ass2}
    \begin{tikzcd}[nodes in empty cells=true]
      & ((W\parr X)\parr Y)\otimes Z \ar[rd,twoheadrightarrow] & \\
      ((W\otimes X)\otimes Y)\otimes Z \ar[r,twoheadrightarrow] \ar[dd,twoheadrightarrow,"\alpha"'] \ar[ru,twoheadrightarrow] & ((W\parr X)\otimes Y)\otimes Z \ar[r,twoheadrightarrow] \ar[d,twoheadrightarrow,"\alpha"] & ((W\parr X)\parr Y)\parr Z \ar[dd,"\alpha^\parr"] \\
      & (W\parr X)\otimes (Y\otimes Z) \ar[rd,twoheadrightarrow] & \\
      (W\otimes X)\otimes (Y\otimes Z) \ar[ru,twoheadrightarrow] \ar[rd,twoheadrightarrow] \ar[dd,twoheadrightarrow,"\alpha"'] & & (W\parr X)\parr (Y\parr Z) \ar[dd,"\alpha^\parr"] \\
      & (W\otimes X)\otimes (Y\parr Z) \ar[ru,twoheadrightarrow] \ar[d,twoheadrightarrow,"\alpha"] & \\
      W \otimes (X\otimes (Y\otimes Z)) \ar[r,twoheadrightarrow] \ar[rd,twoheadrightarrow] & W \otimes (X\otimes (Y\parr Z)) \ar[r,twoheadrightarrow] & W \parr (X\parr (Y\parr Z)) \\
      & W\otimes(X\parr(Y\parr Z)) \ar[ru,twoheadrightarrow] & 
      \ar[from=3-1,to=3-2,"(\text{c})",phantom]
      \ar[from=5-1,to=5-2,"(\text{c})",phantom]
      \ar[from=1-2,to=2-2,"(\text{e})",phantom]
      \ar[from=6-2,to=7-2,"(\text{e})",phantom]
      \ar[from=3-2,to=5-2,"(\text{e})",phantom]
      \ar[from=3-2,to=3-3,"(\text{d})",phantom]
      \ar[from=5-2,to=5-3,"(\text{d})",phantom]
    \end{tikzcd}
  \end{equation}
  where again (d) is the definition of $\alpha^\parr$, (c) is the naturality of $\alpha$ and (e) is the naturality of $e$.
  By the pentagon coherence for $\alpha$, the lower paths of \eqref{eq:ass1} and \eqref{eq:ass2} are equal.
  Therefore the top paths are also equal and we may cancel the epimorphism built of $e$'s to yield the pentagon coherence for $\alpha^\parr$.
  A similar analysis gives the triangle and hexagon coherences which we leave to the reader.
\end{proof}

There is yet another way to describe the tensor product $\parr$ which it will be useful to explain.
Thus far we have taken factorisations in $\C$, but of course its proper $\cosmos$-factorisation system descends to $\C_\mathrm{sep}$ so we can consider the factorisation of the canonical map $\theta_{X,Y}^\textrm{sep}$ involving the localised tensor product $\barotimes$ in $\C_\mathrm{sep}$ instead,
\begin{equation*}
  X\barotimes Y \twoheadrightarrow X\parr' Y \hookrightarrow (X^*\barotimes Y^*)^*.
\end{equation*}
Here, the internal hom of $\C_\mathrm{sep}$ is given by localising that of $\C$, namely $L[i-,i-]$, but since $[X,Y]$ is separated for separated $X$ and $Y$, $[iX,iY] \cong i[X,Y]_\mathrm{sep}$ so the internal hom is the same as in $\C$.
In particular $i(X^*) = i[X,I]_\text{sep} \cong [iX,iI] = (iX)^*$.
Therefore, 
\begin{equation*}
  i(X^*\barotimes Y^*)^* = i(L(iX^*\otimes iY^*))^* \cong (iL( iX^*\otimes iY^*))^* \cong (iX^*\otimes iY^*)^*
\end{equation*}
so that the codomain of $\theta_{X,Y}^\mathrm{sep}$ is isomorphic to that of $\theta_{X,Y}$.
We claim there is an isomorphism $i(X\parr' Y) \cong iX\parr iY$, which arises by considering the following diagram,
\begin{equation*}
  \begin{tikzcd}
    iX\otimes iY \ar[r,"e",twoheadrightarrow] \ar[d,"\eta"',twoheadrightarrow] & iX \parr iY \ar[r,hookrightarrow] & (iX^*\otimes iY^*)^* \\
    i (X\barotimes Y) \ar[ru,"\bar{e}"',twoheadrightarrow] & &
  \end{tikzcd}
\end{equation*}
where because $iX\parr iY$ is separated, the morphism $e$ must factor uniquely through the unit $\eta$ as $e = \bar{e}\eta$.
Since $e,\eta\in\E$ we must have $\bar{e}\in\E$ and thus we have found a factorisation of $\theta_{X,Y}^\text{sep}$ via $iX\parr iY$ which we conclude must therefore be isomorphic to $i(X\parr'Y)$.

\begin{prop}
  Under the same assumptions as the previous proposition, the pair of tensors $(\barotimes,\parr)$ make $\C_\mathrm{sep}$ an isomix symmetric linearly distributive category.
\end{prop}
\begin{proof}
  Consider the following commutative diagram,
  \begin{equation*}
    \begin{tikzcd}
      (X\barotimes Y)\barotimes Z \ar[d,"\alpha"',twoheadrightarrow] \ar[r,twoheadrightarrow] & (X\parr Y)\barotimes Z \ar[r] \ar[d,"\delta^R",dashed] & {[X^*,Y]\barotimes Z} \ar[d] \\
      X\barotimes(Y\barotimes Z) \ar[r,twoheadrightarrow] & X\parr(Y\barotimes Z) \ar[r,hookrightarrow] & {[X^*,Y\barotimes Z]}
    \end{tikzcd}
  \end{equation*}
  with the factorisation system inducing a unique arrow $\delta^R$.
  A similar diagram gives $\delta^L$,
  \begin{equation*}
    \begin{tikzcd}
      X\barotimes (Y\barotimes Z) \ar[d,"\alpha^{-1}"',twoheadrightarrow] \ar[r,twoheadrightarrow] & X\barotimes (Y\parr Z) \ar[r] \ar[d,"\delta^L",dashed] & {X\barotimes [Z^*,Y]} \ar[d] \\
      (X\barotimes Y)\barotimes Z \ar[r,twoheadrightarrow] & (X\barotimes Y)\parr Z \ar[r,hookrightarrow] & {[Z^*,X\barotimes Y]}
    \end{tikzcd}
  \end{equation*}
  We see immediately that both $\delta^R$ and $\delta^L$ are in $\E$ and their naturality follows from that of $\alpha$ and $e$.
  Let us check some of the coherences, the idea is that each one reduces to either the triangle, pentagon or hexagon of $\C$.
  We shall start with one of the distributor-associator coherences.
  The following diagram commutes,
  \begin{equation*}
    \begin{tikzcd}
      ((W\barotimes X)\barotimes Y)\barotimes Z \ar[r,twoheadrightarrow] \ar[d,"\alpha"'] & ((W\parr X)\barotimes Y)\barotimes Z \ar[d,"\alpha"] \\
      (W\barotimes X)\barotimes (Y\barotimes Z) \ar[r,twoheadrightarrow] \ar[d,"\alpha"'] & (W\parr X)\barotimes (Y\barotimes Z) \ar[d,"\delta^R"] \\
      W\barotimes(X\barotimes(Y\barotimes Z)) \ar[r,twoheadrightarrow] & W\parr(X\barotimes(Y\barotimes Z))
    \end{tikzcd}
  \end{equation*}
  as does,
  \begin{equation*}
    \begin{tikzcd}
      ((W\barotimes X)\barotimes Y)\barotimes Z \ar[r,twoheadrightarrow] \ar[d,"\alpha\barotimes 1"'] & ((W\parr X)\barotimes Y)\barotimes Z \ar[d,"\delta^R\barotimes 1"] \\
      (W\barotimes(X\barotimes Y))\barotimes Z \ar[r,twoheadrightarrow] \ar[d,"\alpha"'] & (W\parr(X\barotimes Y))\barotimes Z \ar[d,"\delta^R"] \\
      W\barotimes((X\barotimes Y)\barotimes Z) \ar[r,twoheadrightarrow] \ar[d,"1\barotimes \alpha"'] & W\parr ((X\barotimes Y)\barotimes Z) \ar[d,"1\parr\alpha"] \\
      W\barotimes(X\barotimes(Y\barotimes Z)) \ar[r,twoheadrightarrow] & W\parr(X\barotimes(Y\barotimes Z))
    \end{tikzcd}
  \end{equation*}
  Since the bottom paths of both diagrams are equal by the pentagon coherence for $\alpha$, the top paths are equal and we can cancel epimorphisms to yield the coherence involving $\delta^R$.

  Now for the other distributor-associator coherence involving $\delta^R$.
  The following diagram commutes,
  \begin{equation*}
    \begin{tikzcd}
      ((W\barotimes X)\barotimes Y)\barotimes Z \ar[rr,twoheadrightarrow] \ar[d,"\alpha\barotimes 1"'] & & ((W\parr X)\parr Y)\barotimes Z \ar[d,"\alpha^\parr\barotimes 1"] \\
      (W\barotimes(X\barotimes Y))\barotimes Z \ar[r,twoheadrightarrow] \ar[d,"\alpha"'] & (W\barotimes(X\parr Y))\barotimes Z \ar[r,twoheadrightarrow] \ar[d,"\alpha"] & (W\parr(X\parr Y))\barotimes Z \ar[d,"\delta^R"] \\
      W\barotimes((X\barotimes Y)\barotimes Z) \ar[r,twoheadrightarrow] \ar[d,"1\barotimes\alpha"'] & W\barotimes((X\parr Y)\barotimes Z) \ar[r,twoheadrightarrow] \ar[d,"1\barotimes\delta^R"] & W\parr((X\parr Y)\barotimes Z) \ar[d,"1\parr\delta^R"] \\
      W\barotimes(X\barotimes(Y\barotimes Z)) \ar[r,twoheadrightarrow] & W\barotimes(X\parr(Y\barotimes Z)) \ar[r,twoheadrightarrow] & W\parr(X\parr(Y\barotimes Z))
    \end{tikzcd}
  \end{equation*}
  as does,
  \begin{equation*}
    \begin{tikzcd}
      ((W\barotimes X)\barotimes Y)\barotimes Z \ar[r,twoheadrightarrow] \ar[d,"\alpha"'] & ((W\parr X)\barotimes Y)\barotimes Z \ar[r,twoheadrightarrow] \ar[d,"\alpha"] & ((W\parr X)\parr Y)\barotimes Z \ar[d,"\delta^R"]\\
      (W\barotimes X)\barotimes(Y\barotimes Z) \ar[r,twoheadrightarrow] \ar[d,"\alpha"'] & (W\parr X)\barotimes(Y\barotimes Z) \ar[r,twoheadrightarrow] & (W\parr X)\parr(Y\barotimes Z) \ar[d,"\alpha^\parr"] \\
      W\barotimes(X\barotimes(Y\barotimes Z)) \ar[rr,twoheadrightarrow] & & W\parr(X\parr(Y\barotimes Z))
    \end{tikzcd}
  \end{equation*}
  yielding the desired coherence.
  The reader can convince themselves the distributor-associator coherences involving $\delta^L$ hold similarly.

  Let us also check a distributor-distributor coherence.
  The following diagram commutes,
  \begin{equation*}
    \begin{tikzcd}
      (W\barotimes X)\barotimes(Y\barotimes Z) \ar[r,twoheadrightarrow] \ar[d,"\alpha^{-1}"'] & (W\parr X)\barotimes(Y\barotimes Z) \ar[r,twoheadrightarrow] \ar[d,"\alpha^{-1}"] & (W\parr X)\barotimes(Y\parr Z) \ar[d,"\delta^L"] \\
      ((W\barotimes X)\barotimes Y)\barotimes Z \ar[r,twoheadrightarrow] \ar[d,"\alpha\barotimes1"'] & ((W\parr X)\barotimes Y)\barotimes Z \ar[r,twoheadrightarrow] \ar[d,"\delta^R\barotimes 1"] & ((W\parr X)\barotimes Y)\parr Z \ar[d,"\delta^R\parr1"] \\
      (W\barotimes(X\barotimes Y))\barotimes Z \ar[r,twoheadrightarrow] \ar[d,"\alpha"'] & (W\parr(X\barotimes Y))\barotimes Z \ar[r,twoheadrightarrow] & (W\parr(X\barotimes Y))\parr Z \ar[d,"\alpha^\parr"] \\
      W\barotimes((X\barotimes Y)\barotimes Z) \ar[rr,twoheadrightarrow] & & W\parr((X\barotimes Y)\parr Z)
    \end{tikzcd}
  \end{equation*}
  as does,
  \begin{equation*}
    \begin{tikzcd}
      (W\barotimes X)\barotimes(Y\barotimes Z) \ar[r,twoheadrightarrow] \ar[d,"\alpha"'] & (W\barotimes X)\barotimes(Y\parr Z) \ar[r,twoheadrightarrow] \ar[d,"\alpha"] & (W\parr X)\barotimes(Y\parr Z) \ar[d,"\delta^R"] \\
      W\barotimes(X\barotimes(Y\barotimes Z)) \ar[r,twoheadrightarrow] \ar[d,"\alpha^{-1}"'] & W\barotimes(X\barotimes(Y\parr Z)) \ar[r,twoheadrightarrow] \ar[d,"1\barotimes\delta^L"] & W\parr(X\barotimes(Y\parr Z)) \ar[d,"1\parr\delta^L"] \\
      W\barotimes((X\barotimes Y)\barotimes Z) \ar[r,twoheadrightarrow] & W\barotimes((X\barotimes Y)\parr Z) \ar[r,twoheadrightarrow] & W\parr((X\barotimes Y)\parr Z)
    \end{tikzcd}
  \end{equation*}
  yielding the desired coherence.
  We leave it to the reader to check the rest, which involve similar ideas.
\end{proof}

\subsection{BV Localisation}

We now put together the results of the previous two subsections to get a localisation that has three tensor products $\barotimes$, $\barseq$ and $\parr$, with both $(\barotimes,\barseq)$ and $(\barseq,\parr)$ forming normal duoidal categories and $(\barotimes,\seq)$ forming an isomix symmetric linearly distributive category.

We start with a small but useful proposition.

\begin{prop}\label{prop:smallguy}
  Let $\C$ be a symmetric monoidal $\cosmos$-category with a proper $\cosmos$-factorisation system $(\mathcal{E},\mathcal{M}$).
  Suppose that $[X,-]$ preserves $\mathcal{M}$ for every $X$ in $\C$.
  Let $X$ and $Y$ be separated and $f:X\morph{}Z^*$ be in $\M$.
  Then the arrow,
  \begin{equation*}
    Y\parr X \morph{} [X^*,Y] \morph{[f^*,1]} [Z^{**},Y] \morph{[\eta_Z,1]} [Z,Y],
  \end{equation*}
  is in $\M$.
\end{prop}
\begin{proof}
  The following diagram commutes,
  \begin{equation*}
    \begin{tikzcd}
      & {[X^*,Y ]} \ar[r,"{[f^*,1]}"] \ar[d,"{[1,\eta_Y]}",hookrightarrow] & {[Z^{**},Y]} \ar[r,"{[\eta_Z,1]}"] & {[Z,Y]} \ar[d,"{[1,\eta_Y]}",hookrightarrow] \\
      Y\parr X \ar[ru,hookrightarrow] \ar[r,hookrightarrow] \ar[d,"\cong"] & {[X^*,Y^{**} ]} \ar[r,"{[f^*,1]}"] \ar[d,"\cong"] & {[Z^{**},Y^{**}]} \ar[r,"{[\eta_Z,1]}"] & {[Z,Y^{**}]} \\
      X\parr Y \ar[r,hookrightarrow] \ar[rd,hookrightarrow] & {[Y^*,X^{**} ]} \ar[r,"{[1,f^{**}]}"] & {[Y^*,Z^{***}]} \ar[r,"{[1,\eta_Z^*]}"] & {[Y^*,Z^*]} \ar[u,"\cong"'] \\
      & {[Y^*,X]} \ar[r,"{[1,f]}"',hookrightarrow] \ar[u,"{[1,\eta_X]}"',hookrightarrow]  & {[Y^*,Z^*]} \ar[u,"{[1,\eta_{Z^*}]}"',hookrightarrow] \ar[ru,equal] &
    \end{tikzcd}
  \end{equation*}
  where the bottom right triangle comes from the triangle equation for the continuation monad, $\eta_Z^*\eta_{Z^*} = 1$.
  The bottom path of this diagram is in $\M$ so the top must be too.
  Upon cancelling the final mono, we find the result.
\end{proof}

We will now assume that $\C$ is normal duoidal and make one more assumption beyond those already made on $\C$, namely that the canonical map $X\barotimes Y\morph{} X\barseq Y$ in $\C_\mathrm{sep}$ is in $\E$.
This has a number of consequences.

\begin{thm}\label{thm:BV}
  Let $\C$ be a $\otimes$-symmetric $\otimes$-closed normal duoidal $\cosmos$-category with a proper $\cosmos$-factorisation system $(\mathcal{E},\mathcal{M}$).
  Suppose that,
  \begin{enumerate}
    \item $[X,-]$ preserves $\mathcal{M}$ for every $X$ in $\C$, 
    \item for all separated $X$ and $Y$, $\gamma_{X,Y}$ is an $\M$-embedding, and,
    \item the canonical map $X\barotimes Y\morph{} X\barseq Y$ in $\C_\mathrm{sep}$ is in $\E$.
  \end{enumerate}
  Then,
  \begin{enumerate}
    \item there is a canonical arrow $X\barseq Y\morph{} X\parr Y$ in $\C_\mathrm{sep}$ which is in $\E$, and moreover
    \item the pair $(\barseq,\parr)$ on $\C_\mathrm{sep}$ are normal duoidal.
  \end{enumerate} 
  Therefore $\C_\mathrm{sep}$ is a BV-category without negation.
\end{thm}

\begin{proof}
  We already know $\C_\mathrm{sep}$ has three tensor products $\barotimes$, $\barseq$ and $\parr$ with $(\barotimes,\barseq)$ normal duoidal and $(\barotimes,\parr)$ symmetric linearly distributive.
  
  Consider the following commutative diagram,
  \begin{equation*}
    \begin{tikzcd}
      X\barotimes Y \ar[r,twoheadrightarrow] \ar[dr,twoheadrightarrow] & X\barseq Y \ar[r,"\gamma"] \ar[d,dashed] & (X^*\barseq Y^*)^* \ar[d] \\
      & X\parr Y \ar[r,hookrightarrow] & (X^*\barotimes Y^*)^* 
    \end{tikzcd}
  \end{equation*}
  The factorisation system induces the unique comparison $X\barseq Y\morph{}X\parr Y$ which we can conclude is in $\E$ because the other two arrows in the triangle are (the top one by assumption).

  Since $[X,-]$ preserves $\M$, we have that $\E$ is closed under $X\barotimes -$ for all $X$.
  It now follows that $\E$ is also closed under $X\barseq -$ and $X\parr -$ by the naturality of the comparison maps,
  \begin{equation*}
    \begin{tikzcd}
      X\barotimes Y \ar[r,"1\barotimes f",twoheadrightarrow] \ar[d,twoheadrightarrow] & X\barotimes Z \ar[d,twoheadrightarrow] \\
      X \barseq Y \ar[r,"1\barseq f"'] & X\barseq Z
    \end{tikzcd}
    \hspace{2cm}
    \begin{tikzcd}
      X\barotimes Y \ar[r,"1\barotimes f",twoheadrightarrow] \ar[d,twoheadrightarrow] & X\barotimes Z \ar[d,twoheadrightarrow] \\
      X \parr Y \ar[r,"1\parr f"'] & X\parr Z
    \end{tikzcd}
  \end{equation*}

  To construct the duoidal distributor for $(\barseq,\parr)$ consider the following commutative diagram,
  \begin{equation*}
    \begin{tikzcd}
      (W\barseq X)\barotimes (Y\barseq Z) \ar[r,twoheadrightarrow] \ar[d,"\delta"'] & (W\parr X)\barseq (Y\parr Z) \ar[r] \ar[d,"\delta'",dashed] & {[W^*,X]\seq[Y^*,Z]} \ar[d] \\
      (W \barotimes Y)\barseq(X\barotimes Z) \ar[r,twoheadrightarrow] & (W\barseq Y)\parr(X\barseq Z) \ar[r,hookrightarrow] & {[W^*\barseq Y^*, X\barseq Z]}
    \end{tikzcd}
  \end{equation*}
  where the $\M$-embedding in the bottom right is given by applying Proposition \ref{prop:smallguy} to the arrow $\gamma_{W,Y}:W\barseq Y \hookrightarrow (W^*\barseq Y^*)^*$ which we know by assumption is in $\M$.
  The duoidal coherences for $\delta'$ come from those of $\delta$ in much a similar way as for the coherences for $\alpha^\parr$ etc.
  Let us check one of those coherences.
  The following diagram commutes,
  \begin{equation*}
    \begin{tikzcd}[font=\footnotesize,column sep=small]
      ((U\barseq V)\barotimes(W\barseq X))\barotimes(Y\barseq Z) \ar[r,twoheadrightarrow] \ar[d,"\delta\barotimes 1"'] & ((U\barseq V)\barotimes(W\barseq X))\barseq(Y\parr Z) \ar[r,twoheadrightarrow] \ar[d,"\delta\barseq 1"] & ((U\parr V)\barseq(W\parr X))\barseq(Y\parr Z) \ar[d,"\delta'\barseq1"] \\
      ((U\barotimes W)\barseq(V\barotimes X))\barotimes(Y\barseq Z) \ar[r,twoheadrightarrow] \ar[rd,twoheadrightarrow] \ar[ddd,"\delta"'] & ((U\barotimes W)\barseq(V\barotimes X))\barseq(Y\parr Z) \ar[r,twoheadrightarrow] & ((U\barseq W)\parr(V\barseq X))\barseq(Y\parr Z) \ar[ddd,"\delta'"] \\
      & ((U\barseq W)\barseq(V\barseq X))\barotimes(Y\barseq Z) \ar[ru,twoheadrightarrow] \ar[d,"\delta"] & \\
      & ((U\barseq W)\barotimes Y)\barseq((V\barseq X)\barotimes Z) \ar[rd,twoheadrightarrow] & \\
      ((U\barotimes W)\barotimes Y)\barseq((V\barotimes X)\barotimes Z) \ar[r,twoheadrightarrow]\ar[ru,twoheadrightarrow] \ar[d,"\alpha\barseq\alpha"] & ((U\barseq W)\barseq Y)\barseq((V\barseq X)\barseq Z) \ar[r,twoheadrightarrow] \ar[d,"\alpha^\seq\barseq\alpha^\seq"] & ((U\barseq W)\barseq Y)\parr((V\barseq X)\barseq Z) \ar[d,"\alpha^\seq\parr\alpha^\seq"] \\
      (U\barotimes (W\barotimes Y))\barseq(V\barotimes (X\barotimes Z)) \ar[r,twoheadrightarrow] & (U\barseq (W\barseq Y))\barseq(V\barseq (X\barseq Z)) \ar[r,twoheadrightarrow] & (U\barseq (W\barseq Y))\parr(V\barseq (X\barseq Z))
    \end{tikzcd}
  \end{equation*}
  as does,
  \begin{equation*}
    \begin{tikzcd}[font=\footnotesize,column sep=small]
      & ((U\barseq V)\barotimes(W\barseq X))\barseq(Y\parr Z) \ar[rd,twoheadrightarrow] & \\
      ((U\barseq V)\barotimes(W\barseq X))\barotimes(Y\barseq Z) \ar[r,twoheadrightarrow] \ar[d,"\alpha"'] \ar[ru,twoheadrightarrow] & ((U\parr V)\barotimes(W\parr X))\barotimes(Y\parr Z) \ar[r,twoheadrightarrow] \ar[d,"\alpha"] & ((U\parr V)\barseq(W\parr X))\barseq(Y\parr Z) \ar[d,"\alpha^\seq"] \\
      (U\barseq V)\barotimes((W\barseq X)\barotimes(Y\barseq Z)) \ar[r,twoheadrightarrow] \ar[rd,twoheadrightarrow] \ar[ddd,"1\barotimes\delta"'] & (U\parr V)\barotimes((W\parr X)\barotimes(Y\parr Z)) \ar[r,twoheadrightarrow] & (U\parr V)\barseq((W\parr X)\barseq(Y\parr Z))  \ar[ddd,"1\barseq\delta'"] \\
      & (U\parr V)\barseq((W\barseq X)\barotimes(Y\barseq Z)) \ar[ru,twoheadrightarrow] \ar[d,"1\barseq\delta"] & \\
      & (U\parr V)\barseq((W\barotimes Y)\barseq(X\barotimes Z)) \ar[rd,twoheadrightarrow] & \\
      (U\barseq V)\barotimes((W\barotimes Y)\barseq(X\barotimes Z)) \ar[r,twoheadrightarrow]\ar[ru,twoheadrightarrow] \ar[d,"\delta"] & (U\barseq V)\barotimes((W\barseq Y)\barseq(X\barseq Z)) \ar[r,twoheadrightarrow] \ar[d,"\delta"] & (U\parr V)\barseq((W\barseq Y)\parr(X\barseq Z)) \ar[d,"\delta'"] \\
      (U\barotimes (W\barotimes Y))\barseq(V\barotimes (X\barotimes Z)) \ar[r,twoheadrightarrow] & (U\barseq (W\barseq Y))\barseq(V\barseq (X\barseq Z)) \ar[r,twoheadrightarrow] & (U\barseq (W\barseq Y))\parr(V\barseq (X\barseq Z))
    \end{tikzcd}
  \end{equation*}
  Since the duoidal coherence holds for $\delta$ and the top arrows are epimorphisms we may cancel them to yield the desired coherence. 
  We leave the rest to the reader.
\end{proof}

\subsection{Application to Strong Endoprofunctors}

We assume from now on that $\cosmos$ has a proper $\cosmos$-factorisation system.
This implies that $\StProf_\cosmos(\C)$ does too by noting it is a copresheaf category and then taking objectwise factorisations.

\begin{prop}
  The internal hom $[P,-]$ for the Day convolution preserves $\M$ for every $P$ in $\StProf_\cosmos(\C)$.
\end{prop}
\begin{proof}
  We use \cite[Proposition 4.5]{lucyshyn-wright-factorisation} which immediately implies the result. 
  The idea there is that since $\cosmos$ has a $\cosmos$-factorisation system, its class of maps $\M$ is closed under $\cosmos(V,-)$ for every $V\in\cosmos$ \cite[Theorem 5.7]{lucyshyn-wright-factorisation}.
  The internal-hom of Day convolution in $\StProf_\cosmos(\C)$ is,
  \begin{equation*}
    [P,Q](A,A') = \int_{(C,C')\in D(\cosmos)} \cosmos( P(C,C'), Q(C\otimes A,C'\otimes A') ).
  \end{equation*}
  Let $m:Q\hookrightarrow R$ be in $\M$, then every $\cosmos(P(C,C'),m_{C\otimes A,C'\otimes A'})$ is in $\M$ and one can show these are preserved under taking the end (as a weighted limit) \cite[Proposition 4.5]{lucyshyn-wright-factorisation}.
\end{proof}

So one of the assumptions of Theorem \ref{thm:BV} always holds for $\StProf_\cosmos(\C)$.
Under the remainder of the other assumptions we get a localisation,
\begin{equation*}
  \begin{tikzcd}
    \StProf_\cosmos(\C)_\text{sep} \ar[r, "i", shift left=1ex, ""{name=top},hookrightarrow]
    & \StProf_\cosmos(\C) \ar[l, "L", shift left=1ex, ""{name=bot}] \ar[phantom, "\scriptstyle\top" , from=top, to=bot]
  \end{tikzcd}
\end{equation*}
which is a BV category (without negation).

\subsection{Application to Operator Spaces}

Applying the previous section to $\BanStProf(\mat)\simeq \mns$ we get a reflective subcategory of separated profunctors $\BanStProf(\mat)_\mathrm{sep}$ which we claim is also equivalent to $\os$.
To see this note that for a matrix amplification profunctor $P$ to be separated is for there to exist another matrix amplification profunctor and a map $P\hookrightarrow Q^*$.
We have $Q^* = [Q,\pcomplex{\infty}] \cong \text{CB}(Q,\pcomplex{\infty})$ and this latter space is an operator space \cite[§1.2.19]{blecher}, even when $Q$ is only matricially normed --- the proof in \cite{blecher} only relies on $\pcomplex{\infty}$ satisfying the \hyperref[ax:Linfty]{($L^\infty$)} axiom.
So $P$ embeds completely isometrically into an operator space and is therefore itself an operator space.
Conversely, if $P$ is an operator space then $P\hookrightarrow P^{**}$ is a complete isometry \cite[Proposition 1.4.1]{blecher} so that every operator space is separated.

We use Theorem \ref{thm:day_projective} characterising Day convolution as the projective tensor and the reflector to see that the localised Day convolution must be the projective tensor product,
\begin{equation*}
  \os(L(iX\projtimes iY),Z) \cong \mns(iX\projtimes iY,iZ) = \text{JCB}(iX\times iY,iZ),
\end{equation*}
where the latter is the space of jointly completely bounded maps.

We now need to check two properties in order for $\BanStProf(\mat)_\mathrm{sep} \simeq \os$ to be BV by Theorem \ref{thm:BV}.
We make use of Theorem \ref{thm:sequencing_haagerup} to see that the coend is the Haagerup tensor on matricially normed spaces.
We then call upon some standard results of operator space theory to see that the maps $X\projtimes Y\morph{} X\htimes Y$ are dense and that $X\htimes Y\morph{} (X^*\htimes Y^*)^*$ are complete isometries for all operator spaces $X$ and $Y$ \cite{blecher,pisier}.
As a result $\os$ is a BV-category (without negation).

We finish by showing that the $\parr$ is the injective tensor product $\injtimes$ of operator spaces.
The definition of this tensor given in \cite{blecher} gives a factorisation,
\begin{equation*}
  X\projtimes Y \twoheadrightarrow X\injtimes Y \hookrightarrow \mathrm{CB}(Y^*,X) \cong [Y^*,X],
\end{equation*}
and we note this is precisely the factorisation we used to define the $\parr$, so by the uniqueness of such factorisations we must have $X\injtimes Y\cong X\parr Y$.

\section*{Acknowledgements}
I would like to thank John Selby for his support while a visitor at ICTQT.
JH was supported by the National Science Centre, Poland (Opus project, Categorical Foundations of the Non-Classicality of Nature, project no.\ 2021/41/B/ST2/03149) via an extended visit to ICTQT, University of Gdańsk.

\printbibliography


\end{document}